\documentclass[11pt]{amsart}
\usepackage[T1]{fontenc}
\usepackage{lmodern}
\usepackage{amssymb,amsmath,amsthm,amsfonts,booktabs}
\usepackage[a4paper,left=25mm,right=25mm,top=28mm,bottom=28mm]{geometry}
\usepackage{microtype}
\usepackage{hyperref}
\newcounter{newcounter}[section]
\numberwithin{equation}{section}
\numberwithin{newcounter}{section}
\numberwithin{figure}{section}
\numberwithin{footnote}{section}
\newtheorem{theorem}[newcounter]{Theorem}

\newtheorem{proposition}[newcounter]{Proposition}
\newtheorem{lemma}[newcounter]{Lemma}

\newcommand{\R}{\mathbb R}
\newcommand{\CZ}{\mathrm{CZ}}

\newcommand{\arx}[1]{\href{https://arxiv.org/abs/#1}{arXiv:#1}}
\newcommand{\doi}[1]{\href{https://doi.org/#1}{\nolinkurl{doi:#1}}}
\allowdisplaybreaks[2]

\title[Birkhoff's retrograde orbit conjecture]{Birkhoff's retrograde orbit conjecture in the planar circular restricted three-body problem}
\author{Lei Liu}
\address{School of Mathematics, Shandong University, China}
\email{liulei30@email.sdu.edu.cn}
\author{Pedro A. S. Salom\~ao}
\address{Shenzhen International Center for Mathematics, SUSTech, China}
\email{psalomao@sustech.edu.cn}
\date{}

\begin{document}
\begin{abstract}
We prove Birkhoff's retrograde orbit conjecture for all mass ratios
and all energies below the first Lagrange value. Both bounded components
of the regularized planar circular restricted three-body problem are
dynamically convex. On each component, every retrograde orbit binds a
rational open book by disk-like global surfaces of section. The proof
uses explicit symplectic changes of coordinates and convexity estimates
checked by exact and interval arithmetic. For small mass ratios, we estimate transverse rotation directly near
the critical energy around the heavier primary. We also obtain a $3-2-3$ foliation for every mass
ratio at energies slightly above the first Lagrange value. In each
chamber, this gives infinitely many periodic orbits and infinitely many
collision-free homoclinic orbits to the Lyapunov orbit.
\end{abstract}
\maketitle
\tableofcontents

\section{Introduction}
Two primaries of masses $1-\mu$ and $\mu$, with $0<\mu<1$, move on
circles about their center of mass. A third body of negligible mass moves
in the same plane. We normalize the distance between the primaries and
their angular speed to one. Write $E_c=L_1(\mu)$ for the energy of the
collinear equilibrium between them. For $E<E_c$, the Hill region has two
bounded components. After collision regularization, the energy surface
over each component is diffeomorphic to $\R P^3$.

Birkhoff asked whether a retrograde periodic orbit around either primary
can serve as the boundary of a global surface of section
\cite{Birkhoff}. Here a retrograde orbit projects to a smooth embedded
loop in the interior of the Hill region, surrounding one primary and
traversed once in the direction opposite to the rotation of the
primaries. Birkhoff's shooting argument gives such an orbit on each
bounded component; see also \cite[Theorem~5.1]{LS}.

\begin{theorem}\label{th:main}
Let $0<\mu<1$ and $E<L_1(\mu)$. Both regularized bounded components are
dynamically convex. On each component every retrograde orbit binds a
rational open book whose pages are disk-like global surfaces of section.
\end{theorem}

The boundary of each page covers the binding orbit twice. Its interior
is embedded and transverse to the flow. Every trajectory outside the
binding meets the page in forward and backward time. On the double cover,
the lifted orbit bounds an ordinary disk-like global surface of section.

At $E=E_c$, the two components meet at a saddle-center $l_1$. For $E$
slightly above $E_c$, they form two chambers joined by a neck, and a
Lyapunov orbit appears in the neck. We use the definition of a $3-2-3$
foliation in \cite[Definition~1.7]{LS}.

\begin{theorem}\label{th:323}
For each $0<\mu_0<1$ and all $(\mu,E)$ sufficiently close to
$(\mu_0,L_1(\mu_0))$ with $E>L_1(\mu)$, the regularized bounded
component admits a $3-2-3$ foliation. Its binding consists of a
retrograde orbit in each chamber and the Lyapunov orbit in the neck.
Each chamber contains infinitely many periodic orbits and infinitely
many collision-free homoclinic orbits to the Lyapunov orbit.
If the stable and unstable branches of the Lyapunov orbit in a chamber
do not coincide, that chamber also contains infinitely many
collision-free periodic orbits. All multiplicity statements concern
geometrically distinct orbits.
\end{theorem}

The Lyapunov orbit bounds two hemispheres forming a separating sphere.
In each chamber a rigid cylinder joins the double cover of the retrograde
orbit to the Lyapunov orbit. A family of planes fills the remaining
region. The size of the supercritical energy interval may depend on
$\mu_0$. A collision-free orbit avoids both primaries for its entire
trajectory and is an orbit of the original, unregularized problem.

\subsection*{Structure of the proof}
We prove that every contractible periodic orbit has Conley--Zehnder
index at least three. This holds below the critical energy and on the
regular part of the critical level. We use two methods.

First, we construct symplectic coordinates in which the regularized
component is strictly convex. The momentum fibers in these coordinates
are ellipses. For each fixed momentum normal, we verify strict concavity
of the fiber support function at the critical energy. A second Hessian
inequality propagates this property to every lower energy. The index
bound then follows from the theorem of Hofer, Wysocki and Zehnder
\cite{HWZ}.

Second, near the critical energy around a very heavy primary, we estimate
transverse rotation directly. After subtracting a total derivative, the
angular speed exceeds the speed of the unit tangent to a fixed linear
image of the orbit. The total derivative integrates to zero over a
period, and the total curvature of the image is at least $2\pi$. This
again gives the required index bound.

Each retrograde orbit is a $2$-unknot with rational self-linking number
$-1/2$. The theorem of Hryniewicz and
Salom\~ao \cite[Corollary~1.8]{HS} gives the global sections below
$E_c$. At the critical level, the index estimate rules out the orbits of
rotation number one that appear in the obstruction of \cite[Theorem~1.9]{LS}. That theorem then gives
the $3-2-3$ foliation slightly above $E_c$.

\subsection*{Parameter ranges}
Fix one primary, and let $a$ be its distance to the collinear equilibrium
between the primaries. Set $\delta=(L_1(\mu)-E)/a^2$. The following
table gives the parameter ranges used in the proof. At $\delta=0$,
the differential inequalities are asserted only at regular points.

\begin{center}\small
\begin{tabular}{@{}llll@{}}\toprule
Distance $a$ & Energy & Estimate & Section\\ \midrule
$(0,1/2]$ & $\delta\ge0$ & Convexity in elliptic coordinates & \ref{sec:elliptic}\\
$[1/2,103/128]$ & $\delta\ge0$ & Convexity with a degree five map & \ref{sec:polynomial}\\
$[103/128,221/256]$ & $\delta\ge0$ & Convexity with a degree nine map & \ref{sec:polynomial}\\
$[43/50,1)$ & $\delta\ge1/4$ & Convexity in Levi--Civita coordinates & \ref{sec:low}\\
$[43/50,1)$ & $0\le\delta\le1/4$ & Transverse rotation & \ref{sec:criterion}, \ref{sec:rotation}\\
\bottomrule\end{tabular}
\end{center}

\begin{theorem}\label{th:geom}
If $0<a\le221/256$, there is a regularizing chart on the double cover,
independent of $E$, in which the filled bounded component is convex for
every $E\le L_1(\mu)$. Its boundary has positive definite second
fundamental form at every regular point.
\end{theorem}

At $E=E_c$, the filled component is the closure of one lobe, with two
singular points on the cover. Theorem~\ref{th:geom} covers the lighter
primary for all masses and both primaries when the smaller mass is at
least $7329609875/824651558656\simeq0.00888813$. For smaller masses,
our proof leaves global geometric convexity open on the heavier side for
$0\le\delta<1/4$. Section~\ref{sec:additional} gives a local convex
chart near the saddle in this range.

Section~\ref{sec:history} explains the historical background and the
development of the proof. Sections~\ref{sec:regularization} and
\ref{sec:criterion} give the geometric reduction and derive the global
sections and the supercritical foliation. The required inequalities are established in
Sections~\ref{sec:low}--\ref{sec:polynomial}. Further coordinate
constructions appear in Section~\ref{sec:additional}, and
Section~\ref{sec:binding} supplies the contact, knot and global
convexity arguments. Section~\ref{sec:collision} proves the collision-free
homoclinic conclusion and its consequence for periodic orbits.
Section~\ref{sec:checks} describes the computational
verification and its reproducibility. The use of AI tools is described
in Section~\ref{sec:ai}.

\section{Historical background and development of the proof}\label{sec:history}

\subsection{Global sections and return maps}
The study of Hamiltonian flows through return maps goes back to
Poincar\'e \cite{Poincare12} and Birkhoff \cite{Birkhoff}.
For the restricted three-body problem, Birkhoff connected the retrograde
periodic orbits to the search for global surfaces of section. Such a
section reduces the study of the flow to a return map on a surface.
The difficulty is global: every trajectory outside the boundary must
meet the section in both time directions. The surveys
\cite{SH19survey,PS22survey} describe the subsequent development of global
sections and transverse foliations. The monograph of Frauenfelder and
van Koert \cite{FvKbook} gives a systematic account of the contact and
symplectic approach to the restricted three-body problem.

\subsection{The work of Hofer, Wysocki and Zehnder}
Gromov \cite{Gromov} introduced pseudoholomorphic curves as a tool in
symplectic geometry. Hofer \cite{Hofer} introduced finite-energy curves
in symplectizations and used them to study periodic Reeb orbits. The
work of Hofer, Wysocki and Zehnder provided the foundation for the
methods used here. Their early papers connected finite-energy planes
with the tight contact structure on the three-sphere
\cite{HWZTight,HWZTightII} and established the existence of unknotted
periodic Reeb orbits \cite{HWZUnk}.

Their series on pseudoholomorphic curves in symplectizations developed
the analytic tools needed to turn these curves into transverse
sections. It treats asymptotic behavior near periodic orbits
\cite{HWZI,HWZIV}, embedding and winding controls \cite{HWZII}, and
Fredholm theory \cite{HWZIII}. The estimates for cylinders of small
area \cite{HWZCyl} give further control of degenerating curves.
The compactness theorem of Bourgeois, Eliashberg, Hofer, Wysocki and
Zehnder \cite{BEHWZ} and the intersection theory of Siefring
\cite{Siefring} became important tools in later constructions of
finite-energy foliations and sections with prescribed boundary.

The theorem of Hofer, Wysocki and Zehnder for strictly convex energy
surfaces in $\R^4$ \cite{HWZ} is a central step in this development.
It relates strict convexity to dynamical convexity and produces a
disk-like global surface of section. Their construction of
finite-energy foliations \cite{HWZ03} extends this picture to systems
of transverse sections for nondegenerate Reeb flows on the tight
three-sphere. These results supplied a general method for describing
three-dimensional Hamiltonian dynamics by pseudoholomorphic curves.

\subsection{Prescribed boundaries and symmetric sections}
The existence of a disk-like section does not by itself identify its
boundary with a given retrograde orbit. Hryniewicz developed the
theory of fast finite-energy planes \cite{Hry12}. Hryniewicz and
Salom\~ao \cite{HS11} characterized the periodic orbits that bound
disk-like global sections for nondegenerate Reeb flows on the tight
three-sphere. Hryniewicz \cite{Hry14} established the corresponding
characterization and open-book construction under dynamical convexity
without genericity assumptions.

Rational sections extend this theory to quotients of the three-sphere.
Hryniewicz, Licata and Salom\~ao \cite{HLS15} studied prescribed rational
bindings and gave a dynamical characterization of universally tight
lens spaces. Hryniewicz and Salom\~ao \cite{HS} proved the rational
binding criterion used here: under dynamical convexity on $\R P^3$,
a $2$-unknot with rational self-linking number $-1/2$ binds a rational
open book by global sections.

There are also extensions to more general boundary links.
Hryniewicz, Salom\~ao and Wysocki \cite{HSW23} gave linking and index
conditions for a prescribed link to bound a genus-zero global section.
Hryniewicz, Salom\~ao and Siefring \cite{HSS22} constructed sections,
possibly of positive genus, bounded by finite collections of unknotted
orbits with self-linking number $-1$ for dynamically convex flows on
$S^3$. A complementary approach uses invariant measures and asymptotic
intersection numbers \cite{Hry20}. The relation between transverse
rotation, linking and the existence of further periodic orbits was
developed by Hryniewicz, Momin and Salom\~ao \cite{HMS15}.

Symmetry is particularly useful in celestial mechanics.
Frauenfelder and van Koert \cite{FvKReal} used real holomorphic curves
to obtain symmetric periodic orbits under a real uniruledness
condition on Liouville domains.
Frauenfelder and Kang \cite{FK} proved the existence of invariant
disk-like global sections for dynamically convex star-shaped
hypersurfaces in $\mathbb C^2$ preserved by complex conjugation.
Kim \cite{Kim22} developed further results on symmetric disk-like
sections and applications to the planar restricted three-body problem.
These results concern sections compatible with a reversing symmetry.
The boundary in Theorem~\ref{th:main} is prescribed by the retrograde
family.

\subsection{From the abstract theory to critical energy levels}
In the line of work developed here, the first bridge from the theory
of Hofer, Wysocki and Zehnder to complete systems of transverse
sections near a saddle-center energy was provided by de Paulo and
Salom\~ao \cite{PS18,PS19}. Starting from a strictly convex singular
energy sphere with a saddle-center, they constructed a $2-3$
foliation on nearby regular levels \cite{PS18}. This describes the
dynamics near the critical level and gives a homoclinic orbit to the
Lyapunov orbit. Their subsequent work \cite{PS19} established
multiplicity results for periodic orbits and homoclinics in this
setting.

The convexity and index estimates had their own earlier development.
Salom\~ao \cite{Sal04} gave convexity criteria for mechanical
Hamiltonians, including singular energy levels. Grotta-Ragazzo and
Salom\~ao \cite{GS06} proved index growth for periodic orbits
approaching a saddle-center on a strictly convex critical energy
surface, and constructed disk-like sections on non-regular convex
levels in integrable and near-integrable systems \cite{GS07}.
These results explain the role of convexity and transverse rotation
in the later foliation constructions.

De Paulo, Hryniewicz, Kim and Salom\~ao \cite{DHKS24} developed
genus-zero transverse foliations for weakly convex Reeb flows on the
tight three-sphere, with prescribed index-two binding orbits under
the hypotheses of their theorem. De Paulo, Kim, Salom\~ao and
Schneider \cite{DKSS26} applied this approach to mechanical systems
with several saddle points. Their work includes applications to
the H\'enon--Heiles potential and other classical mechanical models.

These constructions of transverse foliations
\cite{PS18,PS19,DHKS24,DKSS26}
form the background for the applications pursued in
\cite{LS,Hill,Small}. The later work developed the symplectic
coordinate changes, index estimates and chamber constructions
needed for the restricted three-body problem. In particular, the
criterion in \cite{LS} leads to the $3-2-3$ foliations of
Theorem~\ref{th:323}.

\subsection{Earlier results in celestial mechanics}
Applying these general results to classical Hamiltonians requires
precise geometric estimates. Contact type alone does not provide
the index bounds, and convexity depends on the regularizing
coordinates. This has limited the mass and energy ranges in which
the abstract results could be applied.

The regularization of collisions is an essential first step.
The constructions of Levi--Civita \cite{LeviCivita} and Moser
\cite{Moser} replace the collision singularity by a smooth regularized
flow. Their relation to the contact description of the restricted
problem is explained in \cite{FvKbook}.
McGehee \cite{McG} obtained global sections near the heavier primary
in a perturbative small-mass regime. Albers, Frauenfelder, van Koert
and Paternain \cite{AFvKP} established contact type below the first
critical energy and slightly above it. Albers, Fish, Frauenfelder,
Hofer and van Koert \cite{AFFHvK} obtained disk-like global sections
on the double cover near the lighter primary, for each fixed
subcritical limiting energy and sufficiently small mass.

The rotating Kepler limit clarified the difference between geometric
and dynamical convexity. Albers, Fish, Frauenfelder and van Koert
\cite{AFFvK} computed the periodic-orbit indices and proved
dynamical convexity, while showing that the standard Levi--Civita
embedding need not be convex near the critical energy.
Cieliebak, Frauenfelder and van Koert \cite{CFvKFinsler} studied its
Finsler geometry. Frauenfelder, van Koert and Zhao \cite{FvKZ}
constructed a convex symplectic embedding, using the Ligon--Schaaf
transformation \cite{LigonSchaaf} together with Levi--Civita
regularization, and obtained a perturbative extension near the heavier
primary away from collisions. For Hill's lunar problem, Lee
\cite{LeeHill} proved fiberwise convexity of the regularized bounded
component at every subcritical energy.
Fiberwise convexity and strict convexity of the whole regularized
hypersurface are different conditions.

Joung and van Koert \cite{JvK} developed validated computations
of symmetric periodic orbits and indices, and proved convexity
for $0\le\mu\le1/2$ and $2.1\le -E\le2.1+10^{-6}$.
Grisa \cite{Grisa} obtained algebraic reductions of the
Levi--Civita curvature tests and numerical surveys of their
parameter dependence.

The dynamics through the neck has a separate classical history.
Conley \cite{Conley68} studied low-energy transit orbits near collinear
equilibria. Llibre, Mart\'inez and Sim\'o \cite{LMS85} established
transverse homoclinic intersections for Lyapunov families in specified
small-mass and near-critical regimes, together with symbolic dynamics.
Theorem~\ref{th:323} gives a foliation and infinitely many collision-free
homoclinic orbits in both chambers for every mass ratio at energies
sufficiently close to the first critical value. The exclusion of
collisions is proved in Section~\ref{sec:collision} by refining the
homoclinic construction in \cite[Section~8]{LS}; see also
\cite[Sections~5--7]{PS19}.

Other work describes the topology of periodic trajectories and
collision dynamics. Cieliebak, Frauenfelder and van Koert
\cite{CFvKJ} constructed invariants of periodic orbits in the
planar restricted problem using Arnold's $J^+$-invariant.
Frauenfelder and Zhao \cite{FZ} proved an alternative between
periodic collision orbits and infinitely many consecutive collision
orbits on each bounded component below the first critical energy.
Kang and Ruck \cite{KR}
obtained a symmetric collision alternative slightly above that energy.
These results complement the descriptions by transverse sections
and foliations.

In \cite[Theorems~1.13 and~1.16]{LS}, we proved Birkhoff's
conjecture below the first critical energy and constructed $3-2-3$
foliations slightly above it for nearly equal masses. The proof
used explicit symplectic coordinates in which the relevant
critical components are strictly convex at regular points. We
developed this method further for Hill's lunar problem in
\cite{Hill}. For sufficiently small mass ratios, we proved
dynamical convexity and Birkhoff's conjecture on both bounded
components for all $E<L_1(\mu)$, and obtained $3-2-3$ foliations
throughout $L_1(\mu)<E<L_2(\mu)$
\cite[Theorems~1.1 and~1.2]{Small}. Here $L_2$ is the second
critical value. The present paper supplies explicit estimates
that cover every mass ratio.

\subsection{Recent results on global sections and convexity}
Edtmair \cite{Edt} related disk-like global surfaces of section
to symplectic embeddings into cylinders. For a dynamically convex
domain in $\R^4$, he proved that the cylindrical capacity equals
the least symplectic area of such a section. Abbondandolo, Edtmair
and Kang \cite{AEK} proved that every closed characteristic of
minimal action on the boundary of a uniformly convex domain in
$\R^4$ bounds a disk-like global surface of section.

The relation between dynamical convexity and a convex realization
also has important limits. Abbondandolo, Bramham, Hryniewicz and
Salom\~ao \cite{ABHS18} studied the relation between the systolic
ratio, orbit indices and convexity on the three-sphere.
Chaidez and Edtmair \cite{CE} constructed dynamically convex
contact forms on $S^3$ that are not strictly contactomorphic
to the boundary contact form of any convex domain in $\R^4$.
In the present problem, we establish strict convexity where
suitable coordinates are available and use a direct index
estimate in the remaining range.

Cristofaro-Gardiner and Edtmair \cite{CGE} recently proved that
every Reeb flow on a closed three-manifold has a Birkhoff section.
They also proved contact type and the existence of such sections
on every compact regular component of the Moser-regularized
planar circular restricted three-body problem
\cite[Theorem~6]{CGE}. These sections may have positive genus,
and the retrograde boundary orbit is not prescribed.
Theorem~\ref{th:main} specifies rational disks bounded by
retrograde orbits and proves dynamical convexity;
Theorem~\ref{th:323} gives the $3-2-3$ foliation above the
first critical energy.

\subsection{Development of the present proof}
The coordinate constructions and the proof strategy grew out of this
earlier work. During its development, our numerical calculations
indicated that the elliptic--hyperbolic coordinates used near equal
masses continued to give strict convexity on the lighter component for
all mass ratios. We had also found other symplectic changes of
coordinates that gave convexity on the heavier component over further
parameter ranges. These were numerical observations and coordinate
constructions; uniform proofs of the required inequalities were still
needed.

The main difficulty remained near the critical energy around the heavier
primary when the smaller mass approached zero. Our analysis of the
linearized flow showed the strong transverse rotation associated with
long passages near the neck and the slow region of the limiting
problem; see \cite{GS06} and \cite[Section~4, especially Lemma~4.3]{Small}. This gave us
confidence that the required dynamical convexity would hold even where
the available global coordinates did not give strict convexity. For this paper, we needed explicit estimates uniform over the
small-mass range left by the convexity certificates.

We proposed to AI tools the strategy of combining these convexity
estimates with a direct estimate of the transverse rotation of the
linearized flow. One of the coordinate changes used for small mass
ratios was suggested by AI tools. Their central role was to help develop
and implement the computer-assisted proof of convexity and to make this
combined argument quantitative. The required inequalities were verified
using exact and interval arithmetic. The convexity certificates appear in Sections~\ref{sec:low},
\ref{sec:elliptic} and \ref{sec:polynomial}; the rotation estimate and
its verification appear in Sections~\ref{sec:criterion} and
\ref{sec:rotation}. Their conclusion is the uniform bound $\CZ\ge3$
needed here. The specific contributions of AI tools are described in
Section~\ref{sec:ai}.

The earlier papers also provide the geometric structures needed above
the critical energy: the retrograde families, the contact forms and
separating spheres, and the finite-energy-foliation criterion
\cite{LS,Small}. Once the present estimates control the regular critical
lobes for every mass ratio, that criterion gives the $3-2-3$ foliations.
Thus the previous work contributes both the coordinate and index
strategy for Birkhoff's conjecture and the mechanism for the
supercritical conclusion.

\section{Regularization and the index bound}\label{sec:regularization}

Place the primary of mass $m$ at $0$ and the other primary of mass
$n=1-m$ at $1$. Write $x\times y=\operatorname{Im}(\bar x y)$ for
$x,y\in\mathbb C$. After translating position and momentum, take
\[
 H(Q,P)=\tfrac12|P|^2-Q\times P-\frac{m}{|Q|}
 -\frac{n}{|1-Q|}+n\operatorname{Re}Q-\tfrac12n^2 .
\]
This sign of the Coriolis term is obtained from the convention
in \cite{LS} by conjugating both $Q$ and $P$. The equations are
$\dot Q=H_P$, $\dot P=-H_Q$.
Let $a\in(0,1)$ be the distance from $0$ to $L_1$, and put $\beta=1-a$.
The equilibrium equation $m/a^2=a+n(\beta^{-2}-1)$ gives
\[
 D=\beta^2+a^3(2-a),\qquad n=\frac{(1-a^3)\beta^2}{D},\qquad
 M=\frac{m}{a^3}=\frac{3-3a+a^2}{D}.
\]
Since $(1-n)/a^2-a-n(\beta^{-2}-1)$ decreases in each variable,
$n$ decreases with $a$. Thus $a=1/2$ corresponds to equal masses,
and $a=221/256$ gives the mass threshold in Theorem~\ref{th:geom}.

Set $C=M+1/2+n/\beta$. The critical energy is
$E_c=-a^2 C-n-n^2/2$. For $E\le E_c$ set $\delta=(E_c-E)/a^2$.

Use Levi--Civita coordinates \cite{LeviCivita,FvKbook},
$Q=a\bar u^2$, $P=-a\bar v/u$, and put $q=u^2$, $r=|u|^2$.
These signs give
$\operatorname{Re}(\bar P\,dQ)=-2a^2\operatorname{Re}(\bar v\,du)$.
Thus $\sum_j dP_j\wedge dQ_j$ pulls back to
$2a^2\sum_j du_j\wedge dv_j$.
Multiplying $H-E$ by $r/a^2$ gives the smooth Hamiltonian
\[
 K=\tfrac12|v|^2+r(C+\delta+nW(q)-u\times v)-M,\qquad
 W(q)=\frac{1+a\operatorname{Re}q-|1-aq|^{-1}}{a^2}.
\]
We use $X=J\nabla K$, $J(u,v)=(-v,u)$. Completing the square gives
\[
 K=\tfrac12|v-A(u)|^2+V(u),\qquad
 A(u)=iru,\qquad V(u)=r(C+\delta+nW(q))-M-\tfrac12r^3 .
\]
The component over the chosen primary has $r\le1$.
Indeed, on $|q|=1$ the function $W$ is concave in $\operatorname{Re}q$
and has its minimum at $q=1$, where $V=\delta$. At $\delta=0$ we
take the closure of the lobe on the side $r<1$.

The base $V\le0$ in this lobe is a radial disk, smooth away from the
two critical points at $\delta=0$. We verify this and the contact
condition in Section~\ref{sec:binding}.
\subsection*{Contact form and index}
For $E<E_c$ the radial Liouville form
$\alpha_0=\tfrac12(u\cdot dv-v\cdot du)$ is positive on $X$. Radial projection gives
the standard contact structure on the lifted three-sphere and intertwines
the deck involution with the antipodal map.
A contractible orbit downstairs lifts with its capping disk. The
covering and symplectic coordinate changes identify the quotient of
the tangent space by the flow direction, with its induced symplectic
form. A positive constant factor only rescales a frame. Hence the
transverse index on the cover in a frame extending over the disk
equals the index downstairs.

For the general Hamiltonian index theory, see \cite{CZ84,SZ92}.
We use the lower semicontinuous Conley--Zehnder index $\CZ$ in this
capping class. By the winding interval description in
\cite[Section~2]{HS}, $\CZ\ge3$ if every transverse direction turns
through more than $2\pi$ in one period. Dynamical convexity means that
$\CZ\ge3$ for every contractible orbit. Here $\pi_2(\R P^3)=0$.

For a closed hypersurface with positive definite second fundamental
form this bound follows from \cite[Theorem~3.4]{HWZ}. One can use a
radial primitive based at any interior point, since the symplectic
quotient is independent of this choice.

\section{Transverse rotation and total curvature}\label{sec:criterion}

The frame computation below uses the relation between the Hessian and
transverse rotation; see also \cite[Section~2.1]{GS06}.

Let $T=\operatorname{diag}(S,S,S^{-1},S^{-1})$, with $S>0$.
For $z=(u,v)=Ty$ set $G=K\circ T$, $N=\nabla G/|\nabla G|$,
$\tau=JN$, and $\mathcal E=\{N,\tau\}^{\perp}$ at a regular point.
Define
\[
 b(z)=D^2G(y)[\tau,\tau]+
 \min_{w\in\mathcal E,\ |w|=1}D^2G(y)[w,w].
\]
\begin{proposition}\label{prop:rotation}
Let $B$ be any constant invertible real matrix and $f$ a smooth real
function on the regular part of the level. A sufficient condition for
every contractible periodic orbit on a regular component to have
$\mathrm{CZ}\ge3$ is
\begin{equation}\label{eq:fenchel-test}
 b(z)>\left|D_X\left(\frac{BX}{|BX|}\right)\right|+D_X f .
\end{equation}
The same estimate gives transverse rotation greater than one along a
periodic orbit in the regular part of the critical level in the frame
described below.

\end{proposition}
\begin{proof}
Put $I(x_1,x_2,x_3,x_4)=(-x_2,x_1,x_4,-x_3)$.
Since $IJ=-JI$, the vectors $e=IN$, $Je$ form a global symplectic frame
of $\mathcal E$. Orthogonal projection identifies the quotient of the
tangent space by the flow direction with $\mathcal E$ symplectically.
In particular this frame extends over each capping disk on a regular
component. A positive change of speed leaves the transverse linearized
flow unchanged up to reparametrization.

Let $\xi$ be a solution of the variational equation tangent to the
level, and write $w=\xi-\langle\xi,\tau\rangle\tau\ne0$.
Since $\dot\tau=JD^2G\tau$ modulo $\tau$, the projection of $\dot w$
to $\mathcal E$ is the projection of $JD^2G w$.
Moreover $\dot N=D^2G\tau$ modulo $N$, so
$\langle Je,\dot e\rangle=-D^2G[\tau,\tau]$.
The angle $\theta$ of $w$ in this frame satisfies
\[
 \dot\theta=D^2G[w/|w|,w/|w|]+D^2G[\tau,\tau]\ge b(z).
\]
For a periodic orbit $z(t)$, $BX/|BX|$ is the unit tangent to
$Bz(t)$. Its length on the unit sphere is at least $2\pi$ by Fenchel's
theorem; see \cite[Theorem~3.4]{Milnor}. Indeed, otherwise two points $v_0,v_1$ dividing this length
in half satisfy $d(v,v_0)+d(v,v_1)<\pi$ for every point $v$ of the
tangent loop. Thus $\langle v,v_0+v_1\rangle>0$, contradicting closure
of $Bz(t)$. The integral of $D_X f$ over the period vanishes.
It follows from \eqref{eq:fenchel-test} that the angular displacement
over one period is uniformly greater than $2\pi$ for every initial
direction. Iteration gives transverse rotation greater than one and
hence lower semicontinuous Conley--Zehnder index at least three.
\end{proof}

For the heavy primary in the range $a\ge 43/50$, $0\le\delta\le1/4$,
the choice to be tested is
\[
 S=\tfrac{9}{16},\qquad B(u,v)=(u,pv-ciu),\qquad
 p=2,\qquad c=-\tfrac{15}{4}.
\]
Writing $X/|X|=(j,k)\in\mathbb C^2$, take
\[
 f=\tfrac12 u\times k+\tfrac38 v\cdot k.
\]
For evaluation put $Y=JD^2K X$, $h=(X\cdot Y)/|X|^2$ and
$\dot k=(Y_v-hX_v)/|X|$, where subscripts denote the second complex
component. Then
\[
 D_X f=\tfrac12(X_u\times k+u\times\dot k)
  +\tfrac38(X_v\cdot k+v\cdot\dot k),\qquad
 \left|D_X\left(\frac{BX}{|BX|}\right)\right|
 =\min_{s\in\mathbb R}\frac{|BY-sBX|}{|BX|}.
\]

The scaling $T$ selects the
Euclidean metric used for transverse angles. The map $B$ changes only
the curve to which the total curvature estimate is applied. The function
$f$ redistributes the pointwise lower bound along the orbit without
changing its integral. Neither $B$ nor $f$ changes the Hamiltonian flow.
Section~\ref{sec:rotation} verifies \eqref{eq:fenchel-test} on the two
spatial charts, including the limit $\delta=0$ at regular points.

\subsection*{From the estimates to the two theorems}

\begin{proposition}\label{prop:critical}
For each $0<\mu<1$ every contractible periodic orbit on the regular
part of either critical lobe has transverse rotation number greater
than one and lower Conley--Zehnder index at least three.
\end{proposition}
\begin{proof}
On the double cover the regular part of a critical lobe is a
three-sphere with the two preimages of the saddle removed
\cite[Definition~1.10]{LS}. It is simply connected. A contractible
orbit lifts to a closed orbit with a capping disk in this regular part.
The symplectic quotient and the frame in Proposition~\ref{prop:rotation}
are defined on the entire disk. The contact form of
\cite[Theorem~1.6]{LS} induces the same quotient up to the positive
constant in the regularization. Thus the rotation is measured in the
capping class used there.

If $a\le221/256$, use Theorem~\ref{th:geom} and
\cite[Proposition~1.11]{LS} on this lobe. Strict convexity at every
regular point gives the index bound. The two-dimensional winding
criterion gives rotation number greater than one. If $a>221/256$,
the estimates of Section~\ref{sec:rotation} hold at $\delta=0$ along
the whole orbit, since it avoids the saddle. Proposition~\ref{prop:rotation}
gives the result directly. No limit of a family of subcritical periodic
orbits is required.
\end{proof}

\begin{proof}[Proof of Theorem~\ref{th:main}]
For $a\le221/256$ the conclusion $\CZ\ge3$ on the double cover follows
from Theorem~\ref{th:geom} and \cite[Theorem~3.4]{HWZ}.
For $a>221/256>43/50$ use Section~\ref{sec:low} if $\delta\ge1/4$
and Proposition~\ref{prop:rotation} if $0<\delta\le1/4$.
The two charts of Section~\ref{sec:rotation} overlap since
$0.775^2>3/5$. They check the same inequality with the same function
$f$, so crossings of the overlap give no boundary terms.

By Section~\ref{sec:regularization} the bound descends for every
contractible orbit. By Lemma~\ref{lem:knot} the retrograde orbit is a
$2$-unknot of self-linking number $-1/2$. Apply
\cite[Corollary~1.8]{HS} on $L(2,1)=\R P^3$. This gives the rational
open book with the prescribed binding. The double cover is connected
over the complement. Since the open pages are disks, its restriction
is induced by the double covering of the base circle of the open book.
Successive crossings alternate between the two lifts of a page.
Each lifted disk has embedded boundary and is a global surface of section.
\end{proof}

\begin{proof}[Proof of Theorem~\ref{th:323}]
Fix $\mu_0$. Use the retrograde families and their $2$-disks from
\cite[Theorem~1.5]{LS}, and the contact forms and separating spheres
of \cite[Theorem~1.6]{LS}. At the critical energy the double cover of
each retrograde orbit is contractible and has index at least three by
Proposition~\ref{prop:critical}. This bound persists along the families
by lower semicontinuity. Moreover there is no contractible periodic
orbit of rotation number one on either regular critical lobe. In
particular there is none satisfying the additional action and linking
conditions in \cite[Theorem~1.9]{LS}. That theorem applies to both
chambers in a common neighborhood of $(\mu_0,L_1(\mu_0))$. It gives
the stated foliation and the multiplicity of regularized periodic and
homoclinic orbits. The collision-free conclusions follow from
Proposition~\ref{prop:collision-free}.
\end{proof}

\subsection*{How to check the estimates}
For the geometric part, let $N$ be a fixed normal in the momentum
plane. The support function of a fiber in the new coordinates has the
form $A+\sqrt{H^2-\gamma J}$, where $A$ comes from the center,
$H$ is the critical support radius and $\gamma$ is proportional to
$E_c-E$. Section~\ref{sec:elliptic} gives the two Hessian tests in
elliptic coordinates. Section~\ref{sec:polynomial} treats the map
\[
 (z,p)\longmapsto
 \big(\Phi(z),D\Phi(z)^{-T}(p+\nabla G(z))\big)
\]
and gives all coefficients of $\Phi$ and $G$. The gauge changes the
center of the ellipse, and the base map changes its shape through the inverse differential.

For the rotation estimate, the main difficulty is that $X$ vanishes at
the saddle. The outer chart in Section~\ref{sec:rotation} cancels
$1-|u|^2$ from the velocity and acceleration before estimating the
two normalized directions. This permits a check on closed parameter
boxes all the way to the singular limit. Section~\ref{sec:checks}
describes the computations, including the scope of the Lean checks.

\section{Lower energies around the heavier primary}\label{sec:low}
Here $a\ge43/50$ and $\delta\ge1/4$.

We give a two-variable check in exact rational arithmetic. Put
$d=1-ar$, $w=(2-ar)/d^2$ and $e_0=C+\delta$.
The Hessian of $W$ in the $q$-plane has eigenvalues
$|1-aq|^{-3}$ and $-2|1-aq|^{-3}$. Integrating along the segment
from zero gives
\[
 |W|\le r^2/d,\qquad |DW|\le rw,\qquad \|D^2W\|\le 2/d^3.
\]
In particular $|v-A|^2=-2V\le Q_0$, where
\[
 Q_0=2M(1-r)-r(1+2\delta-r^2)
 -\frac{2n}{\beta}\frac{r(1-r)(1+\beta r)}{d}.
\]
For a tangent vector $(h,l)$ with $|h|=1$, set
$t=|u\cdot h|/\sqrt r$. The case $h=0$ is immediate, and at
$r=0$ the full Hessian is positive definite. Put
\begin{align*}
 X_0&=2e_0-r^2(3+2n/d), &Y_0&=2nr^2w,\\
 U_0&=X_0-3Y_0-8nr^2/d^3, &A_1&=1+r(12+4nw).
\end{align*}
Differentiating $V$ gives
\[
 |DV[h]|\ge\sqrt r\,(X_0t-Y_0)_+,\qquad
 D^2V[h,h]\ge U_0-r(A_1-1)t^2 .
\]
Indeed the second derivative of $rW(u^2)$ is
$2W+4(u\cdot h)DW[2uh]+rD^2W[2uh,2uh]+2rDW[h^2]$.
Use $2t\le1+t^2$ in the second term. Also
$|D^2A[h,h]|=2\sqrt r\sqrt{1+8t^2}$.
Tangency gives $(v-A)\cdot(l-DA[h])=-DV[h]$. Consequently for
$Q_0>0$ the tangent Hessian is bounded below by
\[
 U_0-r(A_1-1)t^2+\frac{r(X_0t-Y_0)_+^2}{Q_0}
       -2\sqrt{rQ_0}\sqrt{1+8t^2}.
\]
If $X_0>0$ and $R=X_0^2-A_1Q_0>0$, completing the square gives
\[
 \frac{(X_0t-Y_0)_+^2}{Q_0}-A_1t^2\ge -\frac{A_1Y_0^2}{R}.
\]
When $Q_0=0$, tangency forces $X_0t\le Y_0$, yielding the same bound
with the fraction on the left omitted. Finally,
\[
 2\sqrt{rQ_0}\sqrt{1+8t^2}-rt^2
 \le\max\{6\sqrt{rQ_0}-r,5r/4\}.
\]
For $Q_0\ge9r/64$ the left side increases with $t^2$ on $[0,1]$.
For smaller $Q_0$ use $9r/64$ in its place.
Thus it suffices to verify
\[
 X_0>0,\quad R>0,\quad
 L:=U_0-rA_1Y_0^2/R>5r/4,\quad (L+r)^2>36rQ_0.
\]
These inequalities persist as $\delta$ increases while $Q_0\ge0$.

The script \texttt{rotation/low.py} bisects both sides of each
unresolved rectangle starting from $[43/50,1]\times[0,1]$ at
$\delta=1/4$. It first discards rectangles with a negative upper
bound for $Q_0$. It uses upper bounds for $M,n,w,Y_0,A_1,Q_0$ and
lower bounds for $n/\beta,e_0,X_0,U_0,R,L$. Here $n/\beta$ is
evaluated as $(1+a+a^2)\beta^2/D$. With exact rational endpoints the
test terminates at depth six, with $1060$ terminal rectangles.

\section{Verification of the rotation estimate}\label{sec:rotation}

Here $a\ge43/50$ and $0\le\delta\le1/4$. We give all formulas for
\eqref{eq:fenchel-test}, since in this range the first derivative of $K$
can be small and a direct interval evaluation near the saddle would lose
the sign. The constants $S,B,f$ are the same on both spatial charts.
This is essential for integration over a closed orbit.

\subsection{Pointwise evaluation}
Write $\theta=\arg(u^2)$ and use a fixed rotation at the evaluation point
so that $u=(U,0)$, $U=\sqrt r$. Rotate both pairs of real coordinates
by the same angle. In the $q$-plane the corresponding rotation is by
$-\theta$. This is a change of frame at a point. We differentiate first,
without differentiating the rotation. The eigenvalue, speed and scalar
derivative in \eqref{eq:fenchel-test} are invariant under this simultaneous
change of orthonormal coordinates. The reverser
$(u,v)\mapsto(\bar u,-\bar v)$ preserves $K$, reverses $X$ and makes $f$
odd. The map $B$ commutes with it. Thus the test is unchanged and
$0\le\theta\le\pi$ suffices. At $u=0$ it suffices to take any such frame.

Let $c_\theta=\cos\theta$, $s_\theta=\sin\theta$,
$d=|1-ar e^{i\theta}|$, $\lambda=n/d^3$ and set
\[
 \nu_1=(c_\theta-ar)/d,\quad \nu_2=s_\theta/d,\quad
 k_1=\frac{n c_\theta-\lambda(c_\theta-ar)}a,\qquad
 k_2=\frac{(\lambda-n)s_\theta}a.
\]
The gradient of $nW$ in the rotated $q$-frame is $(k_1,k_2)$, and its
Hessian is $\lambda(\mathrm{Id}-3(\nu_1,-\nu_2)^{\otimes2})$.
Put $h=C+\delta+nW$ and $w_v=v-(0,rU)=(w_1,w_2)$.
Then $X=(-w_v,g)$ with
\[
 g_1=2U(h-Uv_2)+r(2Uk_1-v_2),\qquad g_2=r(2Uk_2+w_1).
\]
The blocks of $D^2K$ are $K_{vv}=\mathrm{Id}$,
$K_{uv}=\left(\begin{smallmatrix}0&-3r\\r&0\end{smallmatrix}\right)$ and
\begin{align*}
 (K_{uu})_{11}&=2h-6Uv_2+10rk_1+4r^2\lambda(1-3\nu_1^2),\\
 (K_{uu})_{12}&=2Uv_1+6rk_2+12r^2\lambda\nu_1\nu_2,\\
 (K_{uu})_{22}&=2h-2Uv_2-2rk_1+4r^2\lambda(1-3\nu_2^2).
\end{align*}
These follow by differentiating $rW(u^2)$ and the term $-r(u\times v)$.
We evaluate the restriction of $D^2G$ in the frame $(IN,JIN)$
in the inner chart and $(I\tau,JI\tau)$ in the outer chart. They differ
by a constant quarter-turn since $IJ=-JI$. A matrix with entries $p,q,q,s$ has smaller
eigenvalue $(p+s)/2-\sqrt{(p-s)^2/4+q^2}$. For the speed term we may
use any real $s$ in the minimum formula above. The programs compute a projection coefficient from the centers of the
affine enclosures and hold this real number fixed throughout the box.
These centers need not be the values at the geometric midpoint of the
box. The estimate is valid for every fixed real coefficient.

\subsection{The inner chart}
In \texttt{rotation/inner.cpp} the variables are
$a,U,z,h_0,\delta$. They run over
\[
 [0.8599999999,1]\times[0,0.775]\times[-1,1]^2\times[0,1/4].
\]
The endpoints are stored in binary64 with room beyond the desired
$a\ge0.86$ and $r\le3/5$. Use
\[
 (c_\theta,s_\theta)=\frac{(-2z,1-z^2)}{1+z^2},\qquad
 w_v=\pm\sqrt{2(M-rh)+r^3}\ \frac{(2h_0,1-h_0^2)}{1+h_0^2}.
\]
Both signs are tested. The code discards negative upper bounds for the
radicand and requires a positive lower bound before differentiable
square-root evaluation. It encloses the same scalar test as above using
$G_0=S^2|g|^2+S^{-2}|w_v|^2$ as the normalizing denominator for the scaled
frame. The two checks used $1\,712\,139$ and $1\,127\,975$ subdivision
nodes, respectively.

\subsection{The outer chart}
For $3/5\le r<1$, set
\[
 \ell=1-r,\quad e=1-ar,\quad t=\ell/e,\quad \sigma=\beta/e=1-at,
 \quad N_0=(1+a+a^2)/D,\quad L=N_0\sigma^3.
\]
Thus $n=N_0\beta^3$, $M=1+\beta N_0(1+\beta)$.
Use $w=e/d$ and the half-angle parameter
\[
 H_0=\sqrt{(1-w)/(1+w)},\qquad j=H_0/t,\qquad
 R=(1+H_0^2)^{-1},\qquad Z=jR/\sqrt{1-e}.
\]
The identity $d^2=e^2+4ar\sin^2(\theta/2)$ gives
\[
 \chi=\sin(\theta/2)=dtZ,\quad
 \nu_1=w-2dt^2Z^2,\quad \nu_2=2tZ\sqrt{1-\chi^2},\quad
 \lambda=Lw^3 .
\]
Take two independent velocity variables by $w_v=\ell(x,y)$. Write
$b_0=x^2+y^2$. The energy equation gives
\begin{align*}
 B_0&=2+r+2N_0\sigma(\beta^2r+1+\beta)
       -\frac{4rL}{a^2} j^2 R(1-d^2 eR),\\
 \delta&=\frac{\ell^2}{2r}(B_0-b_0),\qquad
 h=\frac{M-\ell^2 b_0/2}{r}+\frac{r^2}{2}.
\end{align*}
For the first identity, on the axis $\theta=0$ one has
$W=-r^2/e$ and
\[
 2(M-r(C-nr^2/e))+r^3=
 \ell^2\big(2+r+2N_0\sigma(\beta^2r+1+\beta)\big).
\]
Subtract the off-axis correction using
$a^2(W-W|_{\theta=0})=(1-w)/e-2ar\chi^2$.
These identities remove the small denominator in the energy equation.

The following quantities remove it from the gradient as well. Put
\begin{align*}
 D_1&=2j^2Rt(1+w+w^2)+2dt Z^2w^2(1-d^3),\\
 k_1&=Le\big(tD_1/a-r(1+e)\big),\qquad
 k_2/\ell=2Z\sqrt{1-\chi^2}\,Lw^2(1-d^3)/a,\\
 M_1&=1+r+r^2+
 N_0\sigma\big((2-t)(1+e)-ae+(1-t)^2e(1+e)\big)
 +r^2 L D_1/a .
\end{align*}
Indeed, inserting $c_\theta=1-2\chi^2$ in $k_1$ yields the first
two lines, using $1-w=2t^2j^2 R$. Then $r\sigma=1-t$ gives
$M_1=(M-r^3+r^2k_1)/\ell$. Substituting in $g$ gives
\[
 X/\ell=\left(-x,-y,\frac{2M_1-\ell b_0}{U}-3ry,\
 rx+2rU\frac{k_2}{\ell}\right).
\]
In the frame and speed computations use the pair $X/\ell,Y/\ell$,
where $Y/\ell=JD^2K(X/\ell)$. Both the unit tangent and its derivative
computed from this pair are unchanged. In $D_X f$ the terms involving
the derivative of position still use the true $X$, which explains the
explicit factors $\ell$ in the code.

\paragraph{Coverage.}
One has $0<t\le1$, $e\le0.484$, $d+e\le2$, $3\le N_0\le4$.
The last bounds follow by substituting $0\le\beta\le0.14$ in the
rational expression for $N_0$. Also $R=(d+e)/(2d)$, hence
$1-d^2eR\ge(1-e)^2$. It follows that
\[
 0\le b_0\le B_0\le3+8(1+0.14+0.14^2)<16.
\]
When $t\ge1/3$ we have $j\le3$. Otherwise,
$e=\beta/\sigma\le0.14/(1-0.86/3)<0.20$,
$r>0.93$, $\sigma\ge2/3$. From $B_0\ge0$ we obtain
\[
 j^2\le \frac{3/(N_0\sigma)+2(1+\beta+\beta^2)}
 {4r\sigma^2 R(1-d^2eR)}<9 .
\]
The following two boxes therefore cover the full outer range.
\begin{center}\small
\begin{tabular}{@{}lll@{}}\toprule
Variables & Initial box & Subdivision nodes\\\midrule
$(t,e,j,x,y)$ & $[0,1]\times[0,1/2]\times[0,3]\times[-4,4]^2$ & $15\,717\,188$\\
$(t,d,w,x,y)$ & $[1/4,1]\times[0,2]\times[0,9/32]\times[-4,4]^2$ & $9\,213\,464$\\
\bottomrule\end{tabular}
\end{center}
The first box is used for $tj\le3/4$, with $w=2R-1$ and $d=e/w$.
Otherwise $w<7/25<9/32$ and $t>1/4$, so the second box applies.
In both boxes recover $r=1-te$, $\sigma=(1-t)/r$, $a=1-e\sigma$.
The program \texttt{rotation/outer.cpp} discards boxes only on necessary
conditions, including $(1-0.86t)e\le0.14$, $d+e\le2$, $\chi\le1$,
$b_0\le B_0$ and $\delta\le1/4$. The tests with slightly relaxed endpoints
enlarge the region. A box which gives no decision is subdivided. The formula
for $X/\ell$ is evaluated without a division by $\ell$, even on the limiting
faces. The physical saddle itself is excluded from the angular assertion.

\section{Support functions and the lighter primary}\label{sec:elliptic}

We now prove the geometric assertions in the first three rows of the table.
The coordinates here are fixed as the energy decreases. This allows a
single test of the critical domain and a separate inequality for the
variation of the fiber radii.

\begin{lemma}\label{lem:support}
Suppose a regularized sublevel has elliptical momentum fibers over a
two-dimensional base, with smooth positive shape matrix. Where the fibers
have positive radius, positivity of the tangential Hessian is equivalent
to negative definiteness of the base Hessian of every fiber support
function, for each fixed nonzero momentum covector.
At a regular zero of the squared radius it suffices that the Hessian of
the squared radius be negative on the tangent line to its zero curve.
\end{lemma}
\begin{proof}
Fix the outward momentum normal at the point. Write the boundary as a
graph in that direction. Its second derivative in the other momentum
variable is negative. Maximizing in that variable gives the support
function, whose Hessian is the Schur complement of this negative entry.
At a collapsed fiber the second variation of the defining function
consists of a positive quadratic form in the momentum variation minus
the differential of the center, and the negative of the second variation
of the squared radius on the base tangent line.
\end{proof}

\begin{lemma}\label{lem:persp}
Let the support functions for opposite normals be
$\pm A+\sqrt{H^2-\gamma J}$, where $H>0$, $J\ge0$, $\gamma\ge0$.
Assume for $\gamma>0$ that the closed base lies in the critical
interior and its boundary is a regular zero set of $H^2-\gamma J$.
Suppose $D^2(\pm A+H)<0$ and $D^2(J/H)\ge0$ in the critical interior.
Then the subcritical tests in Lemma~\ref{lem:support} hold for every
$\gamma>0$ on the corresponding lobe.
\end{lemma}
\begin{proof}
Write $b=J/H$. The difference
$H-\sqrt{H^2-\gamma J}=H\phi(b/H)$ is a convex perspective, where
$\phi(s)=1-\sqrt{1-\gamma s}$.
It is increasing in $b$ and decreasing in $H$, since
$\phi(s)-s\phi'(s)\le0$. Now $H$ is strictly concave by averaging the two
critical inequalities. Composition shows that the difference is convex.
At a collapsing fiber use $H^2-\gamma J=H(H-\gamma b)$.
On a tangent vector the second variation there is $H D^2(H-\gamma b)<0$.
We use the lemma where the subcritical boundary is inside the critical
base.
\end{proof}

\subsection{Elliptic coordinates on the lighter component}
In this section let $\rho=a$ be the distance to the equilibrium.
Use $y$ for the hyperbolic coordinate and $x$ for the angular one.
Thus the distance from the chosen primary is $(A-B)/2$ with
$A=\cosh y$, $B=\cos x$. Take $Q=(1-\cosh(y+ix))/2$.
In the notation of Section~\ref{sec:regularization},
$\bar u=i\sinh((y+ix)/2)/\sqrt a$ up to the deck sign. This is a
smooth diffeomorphism onto its image on $|x|<\pi$, with nonzero derivative
also at collision. Its image contains the lobe since $|Q|\le a<1$,
and $|x|\le\arccos(1-2a)$ there. Thus the regularized cotangent
transition extends across collision.
Put $q=A^2-B^2$, $k=1-2m$ and $S_0=32D$. In the gauge of
\cite[Section 9.2]{LS}, up to the sign of the center, the zero level
has Hamiltonian
\[
 \frac12|p-F|^2+\frac{V}{S_0}+\frac{E_c-E}{4}q,\qquad
 F=\tfrac18(\sin 2x,\sinh 2y)
\]
in the order $(y,x)$, with
\[
 V=D\left[q(-8E_c-A^2-B^2+1-2kAB-k^2)-16A+16kB\right].
\]
Indeed the distances to the primaries are $(A\mp B)/2$ and the conformal
factor is $q/4$. For the cotangent lift with variables ordered as $(y,x)$, the original
center $(DQ)^TiQ$ equals $F-\nabla(\sinh y\sin x/4)$. Adding the latter
gradient to the momentum gives the displayed magnetic term. Changing the sign of the center only exchanges opposite
support tests. The apparent poles in $V$ cancel on substitution of the
masses and $E_c$. Below, $P=-2V$, so the critical radius is
$\sqrt{P/S_0}$. By symmetry we work in the first quadrant.

Set
\[
 L=A^2-1,\quad W=1-B^2,\quad U=A^2 L,\quad T_0=B^2W,
\]
\[
 h=AV_A+LV_{AA},\quad g=-BV_B+WV_{BB},\quad j=V_{AB}.
\]
For a unit normal $n_0$ the matrix
\[
 M=P D^2 V+\nabla V\otimes\nabla V+
       \sqrt{S_0}\,P^{3/2}D^2(n_0\cdot F)
\]
is a positive multiple of the negative support Hessian with one choice
of sign. Write
\begin{align*}
 C_0&=P(hg-LWj^2)+hWV_B^2+gLV_A^2-2LWj V_A V_B,\\
 I_1&=4C_0-S_0 P^2(U+T_0),\\
 I_2&=I_1^2-16S_0P\left[T_0(Ph+LV_A^2)^2+U(Pg+WV_B^2)^2\right].
\end{align*}
In $\det M/P$ the constant term is $C_0$. The absolute value of the
linear term is bounded by $\sqrt{I_1^2-I_2}/4$ by Cauchy--Schwarz.
The remaining term is at least $-S_0P^2(U+T_0)/4$ since
$|n_{0,1}n_{0,2}|\le1/2$. Thus $I_1,I_2>0$ imply positive determinant.
At collision the $yy$ entry is positive since $V_A>0$, so continuity
gives positive definiteness everywhere in the connected interior.
At a regular boundary point $P=0$ the surviving $C_0$ is $D^2V$ on
the vector $(-V_x,V_y)$, which proves the required tangent inequality.

For propagation in energy Lemma~\ref{lem:persp} requires convexity of
$q/\sqrt P$, up to a positive factor. Direct differentiation gives
\[
 P^{5/2}D^2(q/\sqrt P)=
 \begin{pmatrix}\mathcal A&-\sqrt{LW}\mathcal H\\
 -\sqrt{LW}\mathcal H&\mathcal B\end{pmatrix}
\]
where
\begin{align*}
 \mathcal A&=P^2(4A^2-2)+P(qh+4LA V_A)+3qLV_A^2,\\
 \mathcal B&=P^2(4B^2-2)+P(qg-4WB V_B)+3qWV_B^2,\\
 \mathcal H&=P(qj+2AV_B-2BV_A)+3qV_A V_B .
\end{align*}
We test $\mathcal A>0$ and $\mathcal F=(\mathcal A\mathcal B-
LW\mathcal H^2)/P>0$. The division is exact as a polynomial identity.

\subsection{The exact sign certificate on the lighter component}
Let $\alpha=(A-1)/(2\rho)$ and $\eta=(1-B)/(2\rho)$. The physical
distance bound gives $\alpha+\eta\le1$. Write $(t,z)$ for the two
auxiliary variables in each row. All numbers in this table are rational.
\begin{center}\small
\begin{tabular}{@{}clllc@{}}\toprule
Chart & $\rho$ & $(\alpha,\eta)$ & $t$ & upper bound for $z$\\\midrule
0 & $[0,1/8]$ & $(t^2z,1-t)$ & $[0,2/3]$ & $17/20$\\
0 & $[1/8,1/4]$ & $(t^2z,1-t)$ & $[0,1]$ & $9/10$\\
0 & $[1/4,3/8]$ & $(t^2z,1-t)$ & $[0,1]$ & $51/50$\\
0 & $[3/8,1/2]$ & $(t^2z,1-t)$ & $[0,1]$ & $123/100$\\
1 & $[0,1/8]$ & $(1-t,t^2z)$ & $[0,2/3]$ & $17/20$\\
2 & $[0,1/8]$ & $(t,z)$ & $[0,1/3]$ & $1/3$\\
\bottomrule\end{tabular}
\end{center}
In chart 0 the top face has $P<0$ for $t>0$. For $\rho\ge1/8$
this separates the collision from larger $z$ in the open lobe, since
$t=0$ is excluded there. For $\rho\le1/8$ and $\eta\ge1/3$, check
$V_A>0$ along $\alpha=t s$, $0\le s\le1$, $\eta=1-t$ (chart 3).
Thus $P$ decreases past the top face. If $\alpha\ge1/3$ use chart 1
and check $-V_B>0$ along $(\alpha,\eta)=(1-t,ts)$ (chart 4).
The top face again has $P<0$. Chart 2 covers the rest.
The tip $t=0$ of chart 1 is outside the lobe when $\rho>0$.
The extra chart at that end controls the approach to the second Hill
equilibrium as $\rho\downarrow0$.

The implementation divides $P,I_1,I_2,\mathcal A,\mathcal F$ by the
positive monomials
\[
 32\rho^3,\quad 2^{14}\rho^7,\quad 2^{28}\rho^{14},\quad
 2^{10}\rho^6,\quad 2^{16}\rho^9
\]
and in chart 0 also by $t^2,t^3,t^6,t^2,t^2$, respectively.
Use a tilde for these quotients. The test for $\widetilde{\mathcal F}$
in chart 0 uses positivity at $z=0$ of both $\widetilde{\mathcal F}$
and $\widetilde P$, and positivity of
\[
 \frac{\widetilde{\mathcal F}(z)\widetilde P(0)-
       \widetilde{\mathcal F}(0)\widetilde P(z)}{tz}.
\]
This avoids sign loss outside the actual base. In the last chart 0 row,
split the $t$ interval in half for this test. In chart 1 the test is
$\widetilde{\mathcal F}-432(1-t)^3\widetilde P>0$.
In chart 2 it is direct. In all three cases the desired conclusion holds
where $P>0$.

For each variable of degree $j$ on $[l/d,h/d]$ the program uses the
coefficients after the substitution $X=(l+hs)/(d(1+s))$ and multiplication
by $d^j(1+s)^j$. Nonnegative coefficients suffice with a positive vertex
coefficient on each included face. The code checks the required vertices
explicitly, excluding only left endpoints assigned to the preceding
interval or excluded tips and $\rho=0$. The script
\texttt{elliptic/verify\_lunar.py} passed 44 tests on 372703 coefficients,
including 441 zeros. Only integer arithmetic is used for signs.

\section{Two polynomial changes in Levi--Civita coordinates}\label{sec:polynomial}
In this section write $d=a$, $\mu=n$, $e=1-d$ and $Jz=iz$.
The tests in the directory \texttt{polynomial} apply on
$3/32\le d\le221/256$ and are independent of the elliptic verification.
Here the base map and the exact momentum translation are chosen together.
Both are fixed on each of two distance intervals, after scaling by $d$.

Take the physical position \(Q=d z^2\), \(z=x+iy\) and write the cotangent momentum as \(d^2p_z\) after the Levi--Civita lift. In terms of Section~\ref{sec:regularization}
we have $z=\bar u$, $p_z=-2\bar v$. Rescaling by this constant changes the symplectic form by a positive constant. The sublevel in these variables has disk fibers

\[
|p_z-2tJz|^2\le B^2-8\delta t,\quad t=|z|^2,\quad
\delta=(E_c-E)/d^2 .
\]

Here \(s=|1-dz^2|\), \(R=1-dt\), and

\[
\frac{B^2}{8}=(1-t)^2\left[\frac{t+2}{2}+
\frac{\mu(e^2t+2-d)}{e^2R}\right]
+\frac{\mu t y^2}{d}\left[2-\frac4{sR(s+R)}\right].
\]

This follows by rationalizing \(1/s-1/R\), since \(s^2=R^2+4dy^2\). On \(t=1\) the right side is negative unless \(y=0\), since \(sR(s+R)\le 2(1-d^2)\). The bounded subcritical lobe containing collision is inside \(t<1\). Its critical limit is in \(t\le1\).

\subsection{Coordinates}\label{coordinates}

Use the polynomial map \(\Phi=(X,Y)\) and the exact gauge \(G\) given by

\[
X=x(1+\sum_i A_i),\qquad Y=y(1+\sum_i C_i),\qquad
G=xy\sum_i D_i.
\]

A row \((c_0,\ldots,c_i)\) denotes the polynomial \(\sum_{j=0}^i c_j x^{2(i-j)}y^{2j}\) divided by the indicated common denominator. The symplectic transformation in regularized variables is

\[
(z,p_z)\longmapsto(\Phi(z),D\Phi(z)^{-T}(p_z+\nabla G(z))).
\]

In the unscaled cotangent momentum the gauge is $d^2G$. For a magnetic center \(-2tJz\), reverse the gauge sign. The two sublevels are then related by a reflection in momentum.

For \(3/32\le d\le103/128\) use denominator 100.

\begin{center}\small\begin{tabular}{@{}llll@{}}\toprule
\(i\) & \(A_i\) & \(C_i\) & \(D_i\) \\
\midrule
$1$ & $-3, -24$ & $10, -1$ & $76, 50$ \\
$2$ & $-11, -42, -2$ & $48, 21, 12$ & $54, 63, -9$ \\
\bottomrule\end{tabular}\end{center}

For \(103/128\le d\le221/256\) use denominator 1000.

\begin{center}\small\begin{tabular}{@{}llll@{}}\toprule
$i$ & $A_i$ & $C_i$ & $D_i$ \\
\midrule
$1$ & $-94, -118$ & $-18, -105$ & $176, 7$ \\
$2$ & $-9, 150, 123$ & $130, 192, 163$ & $347, -62, 26$ \\
$3$ & $189, -91, 29, -19$ & $129, 19, 53, -51$ & $305, 31, -20, 9$ \\
$4$ & $-190, -358, 128, 2, -2$ & $201, -63, 46, 21, 30$ & $224, 54, 9, 31, 12$ \\
\bottomrule\end{tabular}\end{center}

The exact rational calculation in \texttt{chart\_bounds.py} gives the following lower bounds on \(t\le1\).

\begin{center}\small\begin{tabular}{@{}lllll@{}}\toprule
Chart & \(X_x\) & \(Y_y\) & \(X_x-xX_y/y\) & \(\det D\Phi\) \\
\midrule
First & \(41/200\) & \(197/200\) & \(97/200\) & \(711/1250\) \\
Second & \(143/500\) & \(737/800\) & \(29/125\) & \(103103/250000\) \\
\bottomrule\end{tabular}\end{center}

For a polynomial \(\sum c_{kl} u^k v^l\) in \(u=x^2,v=y^2\), take the minimum over \(i+j\le m\) of

\[
\sum c_{kl}\frac{\binom{i}{k}\binom{j}{l}}{\binom m{k+l}\binom{k+l}k}.
\]

These are its Bernstein coefficients on \(u,v\ge0\), \(u+v\le1\), of degree \(m\) equal to the degree bound of the polynomial. The bounds prove injectivity on the disk. Both coordinates preserve the sign of the corresponding variable. In the first quadrant \(X\) increases strictly with \(x\) for fixed \(y\), and its maximum on each horizontal segment decreases with \(y\) along the unit circle, by the third bound. Each nonempty \(X\)-level in this quadrant is therefore a single graph over an interval of \(y\). On it \(dY/dy=\det D\Phi/X_x>0\). Reflection gives the other quadrants. The map is a diffeomorphism onto its image.

\subsection{Two tests for all energies}\label{why-two-tests-suffice-for-every-energy}

Let \(g=\Phi^{-1}\) and \(z=g(\xi)\). For each fixed nonzero support direction \(N\) put

\[
A=(2tJz+\nabla G)\cdot Dg\,N,\quad H=B\,|Dg\,N|,\quad F=|z|\,|Dg\,N|.
\]

The support function of the transformed fiber is \(A+H_\delta\), with \(H_\delta=\sqrt{H^2-8\delta F^2}\). At a point with nonzero fiber radius, negative definite Hessian in \(\xi\) of this function for all \(N\) is equivalent to positive second fundamental form. Indeed, write the hypersurface locally as a graph in the momentum direction \(N\). The second derivative in the remaining momentum variable is strictly negative by ellipticity of the fiber. The Hessian after maximizing in that variable is the Schur complement.

In the interior let \(\rho=H_\delta/H\). For \(z\ne0\),

\[
\rho D^2 H_\delta=D^2H-(1-\rho^2)\frac{H}{F}D^2 F
-\frac{1-\rho^2}{\rho^2}H\,(d\log(H/F))^{\otimes2}.
\]

The program checks the negativity of

\[
S_1=D^2H+D^2A,\qquad
S_2=D^2H+\frac12D^2A-\frac{H}{F}D^2F-H\,(d\log(H/F))^{\otimes2}.
\]

Both signs of \(A\) are included by replacing \(N\) with \(-N\). Use weights \(\rho^2,1-\rho^2\) and \(\rho\le(1+\rho^2)/2\) on each quadratic form to bound \(\rho D^2(A+H_\delta)\) above by a negative quantity. At \(z=0\) the subcritical Hessian decreases by a positive multiple of the identity in the original base directions. Near the saddle an alternative second test avoids a vanishing determinant at a corner. The program checks

\[
S_* = D^2H-2(H/F)D^2 F<0.
\]

The arithmetic mean of \(S_1\) and \(S_*\) implies \(S_2<0\).

At a regular zero of the fiber radius the needed condition is strict negativity of the Hessian of the squared radius on the tangent line to its zero curve in the new base. The momentum part of the defining equation gives a positive definite square after the differential of the fiber center is subtracted. The critical boundary test follows from the determinant with its rank-one term retained below. At a subcritical zero, \(H>0\), \(F>0\) and \(d(H^2-8\delta F^2)\) annihilates the tangent line. Thus \(d\log(H/F)\) vanishes there on that line and the average of the two signs of \(S_2\) gives precisely the strict tangent inequality. Regularity of this boundary follows already from radial monotonicity.

\subsection{Formula evaluated by the programs}\label{formula-evaluated-by-the-programs}

In this subsection $n$ denotes a unit vector and $m$ a second
derivative, independently of the mass notation. All vectors below are in the original regularized base at the point \(z\). For Hessians in the transformed base use arguments \(D\Phi u,D\Phi v\). Normalize \(N=D\Phi n\) at that point for unit \(n\), and hold \(N\) fixed when differentiating. Define

\[
C=(D\Phi)^{-1}D^2\Phi,\qquad T=(D\Phi)^{-1}D^3\Phi,\qquad
L=2tJz+\nabla G,
\]

\[
c=C(u,v),\quad p=C(u,n),\quad q=C(v,n),\quad
m=C(u,q)+C(v,p)+C(c,n)-T(u,v,n).
\]

The first derivative of \(Dg\,N\) in direction \(D\Phi u\) equals \(-p\) and the mixed second derivative equals \(m\). Consequently

\[
D^2A=(D^2L[u,v]-DL[c])\cdot n-DL[u]\cdot q-DL[v]\cdot p+L\cdot m .
\]

For any scalar weight \(b(z)\) the Hessian of \(b|Dg\,N|\) is

\[
D^2 b[u,v]-db[c]-db[u]\,n\cdot q-db[v]\,n\cdot p+
 b\big(n\cdot m+(n\times p)(n\times q)\big).
\]

Here \(\times\) is the planar determinant. These formulas give angular polynomials of degree at most four. In \(S_2\) the terms of degree four cancel.

For the regular box, kind 0, use \((P,Q)=(x,y)\) with \(0\le x\le7/8\), \(0\le y\le1\), the standard frame, \(h=1\) and \(f=B^2\). For kind 1 put \(h=P=1-x\in[0,1/8]\), \(Q=y/h\in[0,4]\), \(f=B^2/h^2\), and use the frame \((-1,Q),(0,1)\). The quotient is evaluated directly by replacing \((1-t)/h\) with \(2-h(1+Q^2)\) and \(y/h\) with \(Q\). For kind 2 the remaining sector has \(P=(1-x)/y\in[0,1/4]\), \(Q=y\in[0,1]\). The program verifies that \(B^2/y^2<0\) wherever \(t\le1\) in that sector, using \((1-t)/y=2P-y(1+P^2)\). The edges $P=0$ in kind 1 and $Q=0$ in kind 2 describe limiting directions at the singular point. Reflection invariance of the base and transformed fibers, with the matching momentum reflection, covers the other quadrants.

Write \(a=hf_P/2\), \(b=f_Q/2\) and \(W=\sqrt f\,\nabla B\). In kind 0 one has \(W=(a,b)\) and in kind 1 one has \(W=(Qb-f-a,b)\). In the chosen frame

\[
\sqrt f\,D^2B=
\begin{pmatrix} R_{11}& f_{PQ}/2\\ f_{PQ}/2& f_{QQ}/(2h)\end{pmatrix}
-\frac{(a,b)^{\otimes2}}{hf}.
\]

Here \(R_{11}=f_{PP}/2\) for kind 0 and \(R_{11}=f_P+h f_{PP}/2\) for kind 1. This uses straight vectors in the frame at the point. The derivatives of the frame are not added to the Hessian.

The code represents \(\sqrt f S_1\) or \(\sqrt f S_*\) as

\[
\begin{pmatrix}U&V\\V&W_2/h\end{pmatrix}
-\frac{(a,b)^{\otimes2}}{hf}.
\]

For \(S_*\) the weight in the Hessian formula above has scaled value \(-hf\), scaled gradient \(W-2hfz/t\), and an extra regular Hessian term \(-2hf(I-z\otimes z/t)/t\). For either test the determinant times \(hf\) equals

\[
f(UW_2-hV^2)-\tfrac{a^2}{h}W_2+2abV-b^2 U.
\]

The apparently singular coefficient \(a^2/h\) is evaluated as \(af_P/2\). At a critical boundary \(f=0\) and \(h>0\), strict positivity of this expression for \(S_1\) forces \(df\ne0\) and strict negative curvature along the boundary tangent. Indeed the surviving expression is minus the regular quadratic form on \((b,-a)\), and the terms containing the tangent derivative of \(B^2\) or its value then vanish.

The second test uses the different scaling \(ht\sqrt f\,S_2\), in the form

\[
\begin{pmatrix}U&V\\V&W_2\end{pmatrix}
-\frac{2t}{f}(a,b)^{\otimes2}.
\]

For clarity, its regular part before the terms involving \(C\) and \(A\) has entries

\[
\frac{t}{2}\begin{pmatrix}h^2 f_{PP}&h f_{PQ}\\h f_{PQ}&f_{QQ}\end{pmatrix}
-\mathbf1_{\text{kind 1}}t\begin{pmatrix}f&b\\b&0\end{pmatrix}
-h^2 f\langle u,v\rangle+h\big(W[u]z[v]+W[v]z[u]\big),
\]

where the final two terms denote bilinear forms evaluated on the frame, and brackets denote scalar products. The remaining terms are \(-h(W_0[c]+W_0[u]\,n\cdot q+W_0[v]\,n\cdot p)+ht\sqrt f\,D^2A/2\), with \(W_0=tW-hfz\). Expanding \(S_2\) directly gives these expressions. The program multiplies this determinant by \(f\). The scaled trace is checked at one angle only. Positivity of the determinant for every angle and continuity then fix the inertia on the entire circle.

\subsection{Angular and interval checks}\label{angular-and-interval-checks}

The angular determinant \(D(\theta)\) has trigonometric degree \(m\le8\) in the first or alternative test, and \(m\le4\) in the second test. For each quadrant the sample directions are rotations of \(((1-u^2)/(1+u^2),\,2u/(1+u^2))\) with \(u=j/N\), \(0\le j<N\). The maximum angular spacing is bounded by \(2/N\). Applying the trigonometric Bernstein inequality \cite{Riesz} twice gives \(\|D''\|_\infty\le m^2\|D\|_\infty\). At each extremum the derivative vanishes. Hence if the sampled values lie in \([l,M]\) with \(l>0\), all values are positive once

\[
l(N^2-m^2/2)>M m^2/2.
\]

Indeed \(\|D\|_\infty\le M/(1-m^2/(2N^2))\) by Taylor's theorem. The code uses 33 and 8.25 instead of 32 and 8 to leave a strict margin for this final comparison. It doubles \(N\) from 8 through at most 512. If this fails, the spatial or mass box is subdivided.

The arithmetic uses IEEE 754 binary64, round-to-nearest, no fast-math or contraction, and affine forms \(c+a u+b v+d w+[-r,r]\) with \(|u|,|v|,|w|\le1\). When multiplying two forms \(X,Y\), write \(R_X=|a_X|+|b_X|+|d_X|+r_X\). The terms omitted from the linear approximation are bounded by \(|c_X|r_Y+|c_Y|r_X+R_XR_Y\). For reciprocals the remainder after the linear term is bounded by \(R_X^2/(c_X^2 \inf X)\). For the square root it is bounded by \(R_X^2/(2\sqrt{c_X}(\sqrt{c_X}+\sqrt{\inf X})^2)\). If the lower endpoint is too small, the code bounds the nonnegative square root by the interval from zero to the square root of the upper endpoint.

For rounding, each basic operation adds an error allowance of \(2^{-43}\) times a majorant for its size, plus \(10^{-240}\). The unit roundoff is \(2^{-53}\). Each displayed elementary formula uses fewer than 64 rounded operations. For products the majorant is \((|c_X|+R_X)(|c_Y|+R_Y)\), and sums use the corresponding sum, which controls cancellation. For inversion and square root the first-order error scale is bounded by the scalar result since \(R_X<c_X\) in those branches. The remainder bounds are separately inflated by \(1+2^{-43}\). For the angular monomials the input \(j/512\) is dyadic, the denominator is at least one, and the absolute error in each monomial is below \(32\cdot2^{-53}\), covered by the extra coefficient-sum allowance in Eval. The magnitude guards bound every stored component by \(10^{45}\), denominators used for inversion or differentiated square roots are at least \(10^{-40}\), and the additive allowance covers any underflow in these formulas. In particular an underflow error in \(R_X^2\) for a reciprocal is also covered by the \(2^{-43}/c_X\) term. All input boxes and subdivisions used in these runs have exactly representable dyadic endpoints. These rules define the interval enclosures used by the floating-point implementation. The source code and the stated arithmetic assumptions are part of the computer-assisted verification.

\subsection*{Subdivision counts}
The rows give the centers and half-widths of the distance intervals.
The entries count all nodes including ancestors. The first four rows
use the degree five chart and the last uses the degree nine chart.

\begin{center}\small\begin{tabular}{@{}lllll@{}}\toprule
Center & Radius & Kind 0 boxes & Kind 1 boxes & Kind 2 boxes \\
\midrule
0.1953125 & 0.1015625 & 37586 & 3264 & 111 \\
0.375 & 0.125 & 31942 & 4116 & 171 \\
0.59375 & 0.09375 & 57074 & 10482 & 179 \\
0.7421875 & 0.0625 & 253772 & 37366 & 529 \\
0.833984375 & 0.029296875 & 349240 & 129440 & 605 \\
\bottomrule\end{tabular}\end{center}

\section{Further changes of coordinates}\label{sec:additional}

The following additional chart gives a short formula on a substantial
part of the heavier component. It also provides a check that overlaps
the polynomial charts.

\subsection{A one-variable change of coordinates}
Keep the elliptic coordinates and notation of the lighter component,
now with $1/2\le\rho\le18/25$. Make the cotangent change
\[
 (y,x)\longmapsto \Phi(y,x)=\left(y,\frac{x+\sin x}{2}\right),
 \qquad (p_y,p_x)\longmapsto\left(p_y,\frac{2p_x}{1+\cos x}\right).
\]
Its derivative is invertible on the lobe since $B\ge1-2\rho>-1$.
Here are the details of the additional sign test. At the point of
evaluation fix a support direction $\zeta$ with
$D\Phi^{-1}\zeta=(V_1,U_1)$ of unit length, and put $u=U_1^2$.
Let $b_0=4(1+B)$, $R=\sqrt{P/S_0}$, $p=\tan(x/2)$.
The negative Hessian of
\[
 (R\,|D\Phi^{-1}\zeta|-F\cdot D\Phi^{-1}\zeta)\circ\Phi^{-1}
\]
in the new variables (with $D\Phi^{-1}$ here evaluated at the old point
as the inverse differential) is pulled back on both arguments by
$D\Phi$ and multiplied by $b_0 S_0 R$. The resulting matrix is
\[
 M_0=
 \begin{pmatrix}
 h'+\sqrt{S_0P}\,U_1\sqrt L\,h_1 &
 -\sqrt{LW}\,j'-\sqrt{S_0P}\,U_1\sqrt W\,j_1\\
 * & g'+\sqrt{S_0P}(U_1\sqrt L\,g_1+V_1\sqrt W\,g_2)
 \end{pmatrix}
 +\frac{b_0}P\nabla V\otimes\nabla V ,
\]
where
\begin{align*}
 h'&=b_0h,\quad j'=b_0j-4uV_A,\\
 g'&=b_0g-4(1+2u)WV_B-4uP(1+(3-u)(1-B)),\\
 h_1&=b_0 A,\quad j_1=-(2A^2-1),\quad
 g_1=(3-2B)A,\quad g_2=-(2B^2+4B+1).
\end{align*}
For instance, when the angular variable varies, the second component of
the inverse differential on $\zeta$ has logarithmic factor $p$.
The first two derivatives of its vector norm at the evaluation point are
$up$ and $u(p'+(2-u)p^2)$. The pullback of the angular Hessian adds
$p$ times the first derivative. These rules give the displayed entries.

Expand
\[
 P\det M_0=d_0+b_1U_1+b_2V_1+b_3 U_1 V_1
\]
using $U_1^2=u$. Put $K_0=2+L+W$, $M_1=K_0+(1-u)(L-W)$,
$N_1=K_0-u(L-W)$ and
\[
 \mathcal D=\begin{pmatrix}
 d_0&b_1&b_2\\ b_1&d_0 M_1/K_0&b_3\\ b_2&b_3&d_0N_1/K_0
 \end{pmatrix}.
\]
Its value on $(1,U_1,V_1)$ is $2P\det M_0$. The polynomial
$K_0^2\det\mathcal D$ is positive for $t>0$ over the full range $0\le u\le1$,
as checked below. At collision and $u=0$ the matrix is positive
definite, so it remains positive by connectedness, including regular points with $P=0$ by the expanded formula. Thus $\det M_0>0$ on the interior.
Its first diagonal entry is positive at collision. At $P=0$ the term
$d_0$ is $b_0$ times the regular matrix part evaluated on
$(-V_x,V_y)$. Positivity is exactly the strict boundary condition
after the coordinate change.

Use chart 0 above and the consecutive quarters of $0\le t\le1$.
In the first quarter the upper bounds on $z$ are $1.54,1.97,2.30$
on the intervals with endpoints $0.50,0.60,0.68,0.72$, respectively.
In the other three quarters use $2,1.4,1.1$ for the entire mass range.
On each strip $V_A>0$, the top has negative $P/t^2$ and the bottom
has positive $P/t^2$. The central intervals in each vertical slice
therefore fit together across adjacent strips, and contain the lobe.
For the determinant divide out $2^{50}\rho^{21}t^9$ and split the
last quarter at $z=0.2,0.4$. The eight boxes have multidegree
$(70,77,40,8)$. All $16\,348\,176$ coefficients are positive in
\texttt{elliptic/critical.py} and \texttt{sign.cpp}.

For the energy inequality of Lemma~\ref{lem:persp} use
$H=R|D\Phi^{-1}\zeta|$ and $J=q|D\Phi^{-1}\zeta|^2$.
The Hessian to be checked is that of $|D\Phi^{-1}\zeta|q/\sqrt P$.
In the notation of the earlier test, the first diagonal entry is unchanged.
Replace $\mathcal B,\mathcal H$ by
\begin{align*}
 \mathcal B'&=\mathcal B+
 \frac{-(1+2u)W(-2BP^2+qPV_B)+u(1+(3-u)(1-B))qP^2}{1+B},\\
 \mathcal H'&=\mathcal H-u(2AP^2+qPV_A)/(1+B).
\end{align*}
Use $(1+B)^2(\mathcal A\mathcal B'-LW(\mathcal H')^2)/P$
in the axis comparison, now removing $2^{18}\rho^9t^2$.
The script \texttt{elliptic/hprop.py} checks these signs on the four
quarters with heights $2.6,2,1.4,1.1$ and $1/2\le\rho\le3/4$.
The stronger range concerns the energy inequality alone.

\subsection{A local obstruction on the heavy side}
Suppose $a>1/2$. Write $H=|P-iQ|^2/2-\Omega(Q)$, so
$\Omega(Q)=m/|Q|+n/|1-Q|+|Q-n|^2/2$, and set $\Omega_*=\Omega(a)$.
Near $L_1$ put $Q=a+X+iY$. Then
\[
 \Omega-\Omega_*=\tfrac12(A_*X^2-B_*Y^2)
 +C_*(X^3-\tfrac32 XY^2)+O(|(X,Y)|^4),
\]
where $\alpha=m/a^3+n/(1-a)^3$, $A_*=1+2\alpha$,
$B_*=\alpha-1$, and
\[
 C_*=\frac n{(1-a)^4}-\frac m{a^4}
 =\frac{(2a-1)(a^2-a+3)}{a(1-a)D}>0 .
\]
Normalize a conformal chart with nonzero derivative at $L_1$ by a
similarity, writing $Q=\phi(w)=a+w+cw^2+O(w^3)$. The magnetic center
may be shifted by any gauge. Convexity requires concavity of the radius
$|\phi'|\sqrt{2(\Omega\circ\phi-\Omega_*)}$, by averaging opposite
support functions. Evaluate the second derivative at $0+$ along
$w=t(-1\pm ik)$, $k^2<A_*/B_*$. The average of the two derivatives is
\[
 -2\frac{3A_*\operatorname{Re} c+C_*-
 ((A_*+4B_*)\operatorname{Re} c+3C_*/2)k^2}
 {\sqrt{A_*-B_*k^2}} .
\]
Taking $k=0$ and then $k^2\uparrow A_*/B_*$ forces
\[
 -\frac{C_*}{3A_*}\le\operatorname{Re} c\le
 -\frac{(3A_*/2-B_*)C_*}{A_*(A_*+B_*)}.
\]
These inequalities are incompatible since $A_*=2B_*+3$.
This explains the use of a nonconformal stretch. The obstruction concerns
regular conformal base charts and their cotangent lifts with a gauge.
It does not exclude general symplectic transformations.

\subsection{A mass-dependent change near the equilibrium}
The preceding obstruction disappears for a simple change in the
direction of the line of the primaries. We give the details since the
size of its quadratic term depends on the mass.

\begin{proposition}\label{prop:local}
For $1/2\le a<1$ a quadratic change of one base coordinate and its
cotangent lift give positive tangential Hessian on the heavy side of
the critical and lower levels near the collinear point. The neighborhood
can be taken uniform after rescaling by $\beta=1-a$.
\end{proposition}
\begin{proof}
Write the physical position as $Q=a+\beta(X+iY)$.
In the kinetic square $|P-iQ|^2/2$, subtract the gradient
$(-\operatorname{Im} Q,2a-\operatorname{Re} Q)$ from $P$, then divide
the shifted momentum by $\beta$. This is a cotangent gauge followed by
a constant rescaling. Divide the energy difference by $\beta^2$. The
resulting Hamiltonian is
\[
 \mathcal K=\tfrac12[p_X^2+(p_Y-2X)^2-AX^2+BY^2]
       -C(X^3-\tfrac32XY^2)+O_4 ,
\]
where $A=A_*$, $B=B_*$ and $C=\beta C_*\ge0$. Here $O_4$ denotes a
remainder of order four with the corresponding estimates on its first
two derivatives. The estimates are uniform since $\beta/a\le1$ and
$m/a^3,n/\beta^3$ are bounded. With $v=a(1-a)$,
$\alpha=(4-2v)/(1-2v-v^2)\in[4,8]$. In particular $A\ge9$ and
$B=(A-3)/2$.

Use the change
\[
 X=x+\lambda x^2,\quad Y=y,\qquad
 p_X=\frac{p_x}{1+2\lambda x},\quad p_Y=p_y,\qquad
 \lambda=1+\frac{4C}{A}.
\]
The coefficient $\lambda$ stays bounded. Put $\eta=p_y-2x$ and
$Z=(x,y,p_x,p_y)$. In the new coordinates $\mathcal K=Q_2+D_3+O_4$,
where
\begin{align*}
 Q_2&=\tfrac12(p_x^2+\eta^2-Ax^2+By^2),\\
 D_3&=-2\lambda x p_x^2-2\lambda x^2\eta-(A\lambda+C)x^3+
       \tfrac32 Cxy^2.
\end{align*}
For $Q_2\le0$ and $x=-1$, use $By^2\le A-\eta^2$ to get
\begin{align*}
 D_3&\ge A-2\sqrt A+C\left(5-\frac{3A}{2B}-\frac{8\eta}{A}
                          +\frac{3\eta^2}{2B}\right)\\
 &\ge A-2\sqrt A+C\left(5-\frac{3A}{2B}-\frac{32B}{3A^2}\right)>0.
\end{align*}
The last bracket is at least $1/2-32/81$. On the compact set of unit
directions with $Q_2\le0$ and $x\le0$, the coordinate $-x$ has a
uniform positive lower bound. Thus for $\mathcal K\le0$, $x<0$ and
$0<\rho=|Z|$ sufficiently small we have $-x\ge c\rho$ and
$D_3\ge c\rho^3$. Indeed any contrary sequence has a limit of normalized
directions in the preceding set, allowing $a=1$ in the coefficients.

Write a tangent vector as $V=bZ+W$ with $W_x=0$. We have
$d\mathcal K(W)=-b\,d\mathcal K(Z)$. Euler's identity gives
\[
 D^2\mathcal K[V,V]=D^2\mathcal K[W,W]
   +b^2(-2\mathcal K+2D_3+O(\rho^4))+O(|b|\rho^2|W|).
\]
The first term is bounded below by a positive constant times $|W|^2$.
Absorbing the last term costs half this bound and $O(b^2\rho^4)$.
This proves strict positivity for every nonzero tangent vector.
The saddle is the only critical point in a sufficiently small neighborhood
by uniform invertibility of the quadratic Hessian. The same chart works
at both lifts. The estimate is local and does not give a transition to
a convex chart on the rest of the lobe.
\end{proof}

\section{Contact form, binding and geometric convexity}\label{sec:binding}
\subsection{The radial contact form}
We use the notation of Section~\ref{sec:regularization}.
We first show that the base is a disk on the regularizing cover. Put
$\Omega(Q)=m/|Q|+n/|1-Q|+|Q-n|^2/2$. At fixed polar angle let
$\rho=|Q|$ and $c=\cos(\arg Q)$. The contribution of the companion
to $\Omega_\rho$ after the linear correction is $n$ times
\[
 F(\rho,c)=\frac{c-\rho}{(1-2\rho c+\rho^2)^{3/2}}-c .
\]
Since $F(0,c)=0$ and $\partial_\rho F\le 2/(1-\rho)^3$,
$F(\rho,c)\le (1-\rho)^{-2}-1$, with equality for $c=1$.
Thus $\Omega_\rho\le-m/\rho^2+\rho+n((1-\rho)^{-2}-1)<0$
when $0<\rho<a$. The upper bound on the right increases to zero at $a$.
On the circle $\rho=a$ the maximum of $\Omega$ occurs only at $Q=a$,
by integration of the same comparison. This proves the assertion about
the base, including regularity of its boundary away from $L_1$.
The two preimages of the chosen collinear point are the only critical
points on the lifted critical lobe.

We now check contact type directly. In the
notation above $\Omega_{\rho\rho}>1$ for $0<\rho<a$.
Indeed, put $s=|1-Q|$ and $e=1-\rho$. Then
\[
 \Omega_{\rho\rho}-1=\frac{2m}{\rho^3}
  +\frac{n}{s^3}\left(\frac{3(c-\rho)^2}{s^2}-1\right).
\]
If $a\le1/2$, use $s\ge e$ and
$2m/a^3-n/\beta^3=(5-7a+a^2)/D>0$.
If $a>1/2$ and $\rho\le1/2$, use $m>n$ and $s\ge\rho$.
For $\rho>1/2$ and $s\le6e/5$ we have
$c-\rho=e-(s^2-e^2)/(2\rho)\ge39e/50>s/\sqrt3$.
Otherwise $s>6e/5$ and
$n/s^3<(5/6)^3 n/\beta^3<2m/a^3$, since
$2m\beta^3/(na^3)\ge2/3$.

Along each ray, $\Omega_\rho^2-2(\Omega+E)$ has negative derivative
and is positive at the regular Hill boundary for $E<E_c$.
Thus $-\Omega_\rho>\sqrt{2(\Omega+E)}=|P-iQ|$, which gives
$dH[Q\partial_Q]>0$. The Liouville field $Q\partial_Q$ lifts to
$(u,v)/2$, and $dK[(u,v)/2]=M>0$ also at collision. This proves
star-shapedness on the cover. In particular the radial Liouville form
$\tfrac12(u\cdot dv-v\cdot du)$ is positive on $X$. Its exterior
derivative is $\sum du_j\wedge dv_j$.
Radial projection is equivariant under
the antipodal map and identifies the contact structure with the standard one.

\subsection{The knot and its framing}

Birkhoff's shooting construction gives a retrograde periodic orbit on
each bounded component for every subcritical energy
\cite{Birkhoff,LS}. See in particular \cite[Theorem~5.1 and its proof]{LS}.
We recall the knot argument for the contact form used here.

\begin{lemma}\label{lem:knot}
A simple periodic orbit projecting to a smooth embedded loop around
the primary in the interior of the Hill region is a $2$-unknot with
rational self-linking number $-1/2$.
\end{lemma}
\begin{proof}
Let the orbit be as in the statement. We verify its knot
type and self-linking directly. Its double cover lifts to a single knot
$\gamma=(u,v)$ on the Levi--Civita sphere. Its projection $u$ is an
embedded loop invariant under $u\mapsto-u$. Since $\dot u=A-v$, along
this knot
\[
 v=A(u)-\sqrt{-2V(u)}\frac{u'}{|u'|}.
\]
Here the prime refers to any positive parametrization.

The base domain containing $0$ is a smooth radial disk. Indeed, on
$q=r\eta$, $|\eta|=1$, the derivative estimate on $W$ gives
\[
 \partial_r(V/r)\ge \frac{M}{r^2}-r-
 nr\frac{2-ar}{(1-ar)^2}>0\qquad(0<r<1),
\]
because $M=1+n(2-a)/(1-a)^2$. Also $V<0$ at the origin and $V>0$
at $r=1$ for $\delta>0$. Isotope $u$ equivariantly to a small circle
inside this disk. Such an isotopy lifts from the isotopy of an essential
simple loop in a punctured disk to a circle. Next deform $A$ to zero
and $V$ to $(r-1)/2$ by linear interpolation. The base domains remain
regular radial disks by the same derivative test, and the small circle
stays in their interiors. Finally move the circle to radius $1/\sqrt2$.
Use the displayed formula for $v$ throughout. This gives a smooth
equivariant family of knots on regular spheres. The spheres can be
identified equivariantly by integrating a deck-equivariant normal vector field along
this family of levels. The final knot is a Hopf circle on the standard
unit sphere, so the original knot projects to an order-two rational
unknot.

We track the framing since the intermediate knots need not be
trajectories. At every step let $X$ denote the current Hamiltonian
vector field and $\pi(u,v)=u$. Put $c_0=|u'|/\sqrt{-2V(u)}$. Since
$\gamma'-c_0X$ is vertical, the shear
\[
 Lw=w+\frac{\langle d\pi(w),u'\rangle}{|u'|^2}
              (\gamma'-c_0X)
\]
is invertible on the tangent space of the level and takes $c_0X$ to
$\gamma'$. Thus $L(IN)$ frames the normal bundle of the knot in the
level, with $N$ the unit gradient and $I$ as above, using $S=1$.
At both endpoints $L$ is the identity. The initial framing agrees
modulo the flow with a global nonzero section of the lifted contact
plane field by projection along $X$. At the final Hopf circle
$\gamma(t)=e^{tJ}\gamma(0)$, its framing is
$IN(t)=e^{-tJ}I\gamma(0)$, of linking number $-1$.
This proves self-linking $-1$ upstairs. To see the factor downstairs,
lift a spanning $2$-disk to a disk $D$ for $\gamma$, and let $\gamma'$
be the push-off along a contact section extending over $D$. Denote the
covering by $\Pi$ and the deck map by $\iota$. Then
\[
 (\Pi D)\cdot(\Pi\gamma')=D\cdot\gamma'+D\cdot\iota\gamma'=-2.
\]
The second intersection is the same as the first since $\iota$ preserves
the oriented knot. Dividing by the square of the covering degree gives
rational self-linking $-1/2$.
\end{proof}

\subsection{Convexity of the filled lobe}
\begin{proof}[Proof of Theorem~\ref{th:geom}]
The tests in Sections~\ref{sec:elliptic} and \ref{sec:polynomial},
combined with Lemma~\ref{lem:support}, give positive definite second
fundamental form on the regular part of the boundary in each stated chart.
The compact regular subcritical hypersurfaces with positive second fundamental
form bound strictly convex bodies by the global convexity theorem for complete locally convex
hypersurfaces \cite{Heijenoort}. In each of the geometric charts the filled critical
lobe is the closure of the increasing union of these bodies. Indeed, the
interior is exhausted by lowering the energy by arbitrarily small amounts,
and the regular boundary and both tips are in its closure.
This proves convexity of the filled critical lobe. A boundary segment
would contain a regular point and contradict the strict curvature there.
This argument concerns each lobe separately.
\end{proof}

\section{Collision-free homoclinic orbits}\label{sec:collision}

Fix parameters in the supercritical range of Theorem~\ref{th:323}.
Let $P_2$ be the Lyapunov orbit and let $\Lambda$ be the union of the
two collision circles on the regularized energy surface. We refine
the homoclinic construction of \cite[Section~8]{LS}, which follows
\cite[Sections~5--7]{PS19}. The only additional issue is to choose
trajectories that avoid $\Lambda$.

\subsection{Collisions and invariant manifolds}

The contact form $\alpha$ supplied by \cite[Proposition~6.8(ii)]{LS}
agrees near each primary with the form induced by the Liouville field
centered at that primary. The interpolation is supported near the neck.
In the Levi--Civita coordinates of Section~\ref{sec:regularization},
the pullback of $\alpha$ is therefore a positive constant multiple of
\[
 \alpha_0=\tfrac12(u\cdot dv-v\cdot du).
\]
At collision the regularized Hamiltonian and its vector field satisfy
\[
 u=0,\qquad K=\tfrac12|v|^2-M=0,\qquad X=(-v,0),\qquad M>0.
\]
Thus the collision circle is real analytic,
$\alpha_0|_{T\Lambda}=0$, and $\alpha_0(X)=M>0$ there.
These properties descend from the local regularizing cover. In
particular, $\Lambda$ is a closed real-analytic Legendrian link for
the same contact form used in the foliation theorem. The orbit $P_2$
and a sufficiently small neighborhood of it are disjoint from $\Lambda$.
At these regular energies, the regularized Hamiltonian field is
analytic and nonvanishing, and the Reeb field is a positive time
reparametrization of it.

We use the intrinsic manifold structures on stable and unstable
manifolds. These manifolds need not be properly embedded.

\begin{lemma}\label{lem:collision-discrete}
Let $X$ be a nonvanishing real-analytic vector field on a compact
real-analytic three-manifold. Suppose that the Reeb vector field of a
smooth contact form $\alpha$ is a positive time reparametrization of $X$.
Let $P$ be a hyperbolic periodic orbit, and let $\Lambda$ be a finite
union of pairwise disjoint, closed, embedded, real-analytic Legendrian
circles disjoint from $P$. Then $\Lambda\cap W^s(P)$ and $\Lambda\cap W^u(P)$ are
closed and discrete in the intrinsic topologies. Each intrinsically
compact subset of either invariant manifold meets $\Lambda$ in
finitely many points.
\end{lemma}

\begin{proof}
The analytic stable manifold theorem, applied to a Poincar\'e map and
then saturated by the flow, gives real-analytic immersed manifolds
$W^s(P)$ and $W^u(P)$; see \cite[Theorem~A]{AM06}. Positive time
reparametrization preserves these weak invariant manifolds. We prove
the assertion for $W^s(P)$.

Write $\psi^t$ for the Reeb flow. Its strong stable leaves satisfy
\[
 TW^{ss}=TW^s(P)\cap\ker\alpha.
\]
Indeed, $(\psi^t)^*\alpha=\alpha$, and a strongly stable tangent
vector $v$ contracts exponentially as $t\to+\infty$. Its forward
orbit approaches $P$, so
$\alpha(v)=\alpha(D\psi^t v)\to0$. Both sides are one-dimensional,
since the Reeb field is tangent to $W^s(P)$ and has $\alpha$-value
one. Every strong stable leaf contains its asymptotic phase point on $P$.

Suppose that $z$ is an intrinsic accumulation point of
$\Lambda\cap W^s(P)$. Work in a local embedded analytic sheet of
$W^s(P)$ through $z$. Near $z$, write
$\Lambda=\{F_1=F_2=0\}$, with analytic defining functions having
independent differentials. Since $\alpha(X)>0$ and $\Lambda$ is
Legendrian, $X(z)$ is not tangent to $\Lambda$. After interchanging
the functions, assume $dF_1(X(z))\ne0$. The set
\[
 \Gamma=\{F_1|_{W^s(P)}=0\}
\]
is then a regular analytic curve near $z$. The function
$F_2|_\Gamma$ has accumulating zeros, so it vanishes on an arc
through $z$. This arc lies in $\Lambda\cap W^s(P)$ and is tangent
to $TW^s(P)\cap\ker\alpha$. It is therefore an arc of a strong
stable leaf $L$.

Let $A\subset L$ consist of the points having a neighborhood in $L$
contained in $\Lambda$. This set is nonempty and open. It is also
closed in $L$. To see this, a limit point belongs to $\Lambda$ by
closedness, and the preceding local analytic argument produces an
arc of $\Lambda$ in $W^s(P)$ through that point. Uniqueness of
integral curves of $TW^s(P)\cap\ker\alpha$ identifies this arc
with an arc of $L$. Connectedness gives $A=L$, contradicting
$L\cap P\ne\emptyset$ and $\Lambda\cap P=\emptyset$.

There are no intrinsic accumulation points. The intersection is
closed because $\Lambda$ is closed and the invariant-manifold
immersion is continuous. It is therefore finite on every intrinsic
compact subset. The unstable case uses strong unstable leaves and
negative time. The proof uses no analyticity of $\alpha$ or of its
strong stable foliation.
\end{proof}

\subsection{Homoclinics and the conditional periodic conclusion}

\begin{proposition}\label{prop:collision-free}
For the parameters of Theorem~\ref{th:323}, each chamber contains
infinitely many geometrically distinct collision-free homoclinic
orbits to $P_2$. If its stable and unstable branches do not coincide,
these homoclinics can be chosen transverse, and the chamber also
contains infinitely many geometrically distinct collision-free
periodic orbits.
\end{proposition}

\begin{proof}
Fix one chamber. The foliation and the existence of a regularized
homoclinic to $P_2$ have already been obtained from
\cite[Theorem~1.9]{LS}. Let $W^s,W^u$ denote the corresponding
stable and unstable branches. Choose a small local block around
$P_2$ whose closure is disjoint from $\Lambda$.

\emph{Noncoincident branches.}
Suppose first that $W^s\ne W^u$. We use the incoming and outgoing
annuli $A^s,A^u$ and the global transition map $G$ from
\cite[Section~8]{LS}; see also \cite[Sections~5--6]{PS19}.
In analytic coordinates $(\theta,r)$ on these annuli, the local
stable and unstable branches are given by $r=0$. The local passage
on the side that stays in the chamber is
\[
 l(\theta,r)=(\theta+\Delta(r),r),\qquad
 \Delta(r)=g(r)-h(r)\log r,\qquad r>0,
\]
where $g,h$ are analytic and $h(0)>0$. Choose the seed to be a
special homoclinic orbit as in \cite[Section~6]{PS19}, as used in
\cite[Section~8]{LS}. Let $G$ follow the entire compact segment of
this seed from $A^u$ to $A^s$, including its fixed finite itinerary
through any intermediate sections. The seed may meet $\Lambda$:
the regularized flow is analytic there, so $G$ and its Hamiltonian
flight time $\tau$ are analytic near the seed intersection.

The special homoclinic construction gives open arcs
$\eta_u\subset G(A^u\cap W^u_{\mathrm{loc}})\cap\{r>0\}$ and
$\eta_s\subset A^s\cap W^s_{\mathrm{loc}}$, whose closures have
an endpoint at the incoming intersection of the seed and satisfy
$G^{-1}(\eta_s)\subset\{r>0\}$. The infinitely many transverse intersections
\[
 l(\eta_u)\cap G^{-1}(\eta_s)
\]
give infinitely many geometrically distinct homoclinics. Between
their local tails, these orbits follow $G$, then $l$, then $G$.
We explain why only finitely many of them can collide.

Choose small closed arcs $I^u\subset A^u\cap W^u_{\mathrm{loc}}$
and $I^s\subset A^s\cap W^s_{\mathrm{loc}}$ that contain
$G^{-1}(\eta_u)$ and $\eta_s$, respectively, and whose closures
remain inside the domains of $G$ and $G^{-1}$. Let $\phi^t$ be
the regularized Hamiltonian flow and set
\begin{align*}
 \Sigma^u&=\{\phi^{t\tau(a)}(a):a\in I^u,\ 0\le t\le1\},\\
 \Sigma^s&=\{\phi^{-t\tau(G^{-1}b)}(b):b\in I^s,\ 0\le t\le1\}.
\end{align*}
The flow acts continuously on each intrinsic invariant manifold,
and the flight times are bounded on these compact parameter sets.
Only the intervening local passage can have unbounded flight time.
Hence $\Sigma^u$ and $\Sigma^s$ are intrinsically compact subsets
of $W^u(P_2)$ and $W^s(P_2)$, respectively.

Each secondary homoclinic consists of a past local tail, a first
global excursion in $\Sigma^u$, a local passage, a last global
excursion in $\Sigma^s$, and a future local tail. The tails and
the local passage stay in the collision-free block. The global
transition tube is chosen inside the chamber, and the local passage
uses $r>0$, so these homoclinics stay in that chamber.
Lemma~\ref{lem:collision-discrete} implies that
\[
 \Lambda\cap(\Sigma^u\cup\Sigma^s)
\]
is finite. Distinct trajectories of the regularized flow cannot
share a phase-space point. Thus only finitely many of the secondary
homoclinics meet $\Lambda$. Infinitely many are collision-free
and transverse.

\emph{Coincident branches.}
Suppose now that $W^s=W^u$. Their common branch consists of
homoclinic trajectories. It contains uncountably many geometric
orbits: a transverse interval is uncountable, whereas each trajectory
meets it in at most countably many points. By
Lemma~\ref{lem:collision-discrete} and a countable intrinsic compact
exhaustion, $\Lambda\cap W^s(P_2)$ is at most countable.
Each of its points determines one trajectory. At most countably
many homoclinics can therefore collide, leaving infinitely many
collision-free homoclinics in the chamber.

\emph{Periodic orbits when the branches do not coincide.}
Choose a collision-free transverse homoclinic $\gamma$. The set
$P_2\cup\gamma$ is compact and disjoint from $\Lambda$. The
Birkhoff--Smale construction \cite[Part~I, Theorem~(5.5)]{Smale67}
can be carried out in a neighborhood of this set whose closure
avoids $\Lambda$. Use the local passage on the side that remains
in the chamber and the global tube along $\gamma$. All segments
between returns then stay in the chamber and avoid collisions.
The resulting horseshoe gives infinitely many geometrically distinct
collision-free periodic orbits.

Finally, the regularized-to-physical time factor is positive and
bounded above and below on each collision-free homoclinic together
with $P_2$, and on the compact invariant set just constructed.
The homoclinics are therefore defined for all physical time, and
the periodic trajectories have finite physical periods. The same
argument applies to the other chamber.
\end{proof}

\section{Computer-assisted estimates}\label{sec:checks}

For general accounts of validated numerics and rigorous floating-point
verification, see \cite{Rump,Tucker}. We describe below the arithmetic
rules, source files and verification output used in this proof.

\subsection*{Arithmetic in the two rotation programs}
The affine enclosure rule described for the polynomial charts is used
with five independent variables. For a box represented by
$c+\sum_{i=1}^5a_i s_i+[-\epsilon,\epsilon]$, $|s_i|\le1$, let
$R=\sum_i|a_i|+\epsilon$. For example, in the reciprocal rule we keep
$1/c-\sum_i a_i s_i/c^2$ and include
$\epsilon/c^2+R^2/(c^2(c-R))$ in the error when $c>R$.
The square-root rule follows from the identity
\[
 \sqrt{c+h}-\sqrt c-\frac{h}{2\sqrt c}
 =-\frac{h^2}{2\sqrt c\,(\sqrt{c+h}+\sqrt c)^2}.
\]
A positive scalar $d_0$ gives the one-sided bound
$\sqrt v\le(d_0+v/d_0)/2$ for $v\ge0$, used only to majorize a norm.
The projection parameter in the speed estimate is an arbitrary fixed
binary64 number in each box. Thus it needs no accuracy guarantee.

In \texttt{inner.cpp} the operation error scale is $2^{-45}$ and the
radius inflation factor is $1+2^{-43}$ with an additive $10^{-200}$.
The interval constructor enlarges the half-width to include midpoint
rounding. In \texttt{outer.cpp} the initial rectangles and their bisections
are dyadic. The basic error scale is $10^{-12}$ times one plus a bound
on the magnitude of the terms, with endpoint padding $10^{-13}$ and
remainder inflation at least $1+10^{-12}$. In both cases the size
bounds include the sums of absolute values before cancellation.
Each rounding majorant involves fewer than 100 rounded scalar
operations, counting repeated factors. Guards and comparisons are
handled separately. Their accumulated relative error on a positive
majorant is bounded by $100\,2^{-53}/(1-100\,2^{-53})$.
The reciprocal and square-root derivatives multiply variations of
magnitude at most the center in the differentiable branches.
The outer program splits when a required denominator is too small.
The original endpoints have denominator at most $2^9$ and the depth
limit is 39. This keeps dyadic centers exact in binary64.
For the angular square root it also uses an interval from zero when
necessary. Each check must succeed on every terminal box. The verification
depends on the implementations and on ordinary IEEE binary64 behavior
as specified in the package.

\subsection*{Reproduction and supplementary files}
The supplementary material includes the reference certificate and a
second verification using directed rounding. The accompanying guide
maps the source files to the sections of this version. The original
archives and their checksums are retained, so the reference calculations
can be reproduced without changing the verification sources.

In the reference certificate, run \texttt{bash run\_all.sh primary}.
This runs the lighter-component elliptic test, the two polynomial
charts, the rational low-energy test and both rotation charts. Running
\texttt{bash run\_all.sh} also includes the additional one-variable
stretch. The package contains the source, the subdivision counts and
the output of the sign checks. The script \texttt{replay.sh} repeats the
floating-point parts with larger error allowances and different
optimization flags. The supplied logs record successful runs of both
versions. The script \texttt{identities.py} checks the Hessian, the
transverse frame, the cancellations near the saddle and the variation of
the fiber radius by symbolic differentiation and exact rational
identities.

The second verification replaces the fixed rounding allowances in the
affine operations by directed arithmetic and repeats the sign tests.
Its instructions, source files and output are included in the
supplement. This implementation requires AVX-512F with explicit
rounding instructions; that requirement applies only to the second
verification. It also checks the polynomial signs by a separate exact
calculation. The two implementations use the same geometric formulas.
Their agreement tests the arithmetic and implementation, while the
analytic reduction remains the argument given in the paper.

\subsection*{Scope of the Lean checks}
The supplementary files use Lean 4.19.0, with Mathlib v4.19.0 where
indicated. Kernel evaluation in \texttt{LowEnergy.lean} verifies the
finite subdivision test of Section~\ref{sec:low} with exact fractions.
Its reference output gives 1413 nodes, 1060 terminal rectangles, depth
six and zero failures. The file \texttt{Rotation.lean} checks polynomial
identities over the integers. The file \texttt{RealEstimates.lean}
checks the scaled Hessian entries over the reals, the Rayleigh and
projection estimates, the two branches of the completion of the square,
the support-Hessian propagation inequality, the angular comparison and
the incompatibility in the conformal obstruction.

Two further files extend these checks. The file \texttt{Tangent.lean}
verifies the scalar estimate in Section~\ref{sec:low} and the implication
from the bounds on a rectangle to pointwise positivity, including a
collapsed fiber. The file \texttt{FenchelRotation.lean} verifies the
closed-curve comparison underlying Proposition~\ref{prop:rotation},
under its stated regularity, rate and periodicity hypotheses.
The additional file \texttt{CollisionFree.lean} verifies the finite and
countable selection steps in Proposition~\ref{prop:collision-free}.
Its inputs include finite collision sets on the two compact excursions,
a countable exhaustion with finite collision intersections, and
countable trajectory fibers on an uncountable transverse set.
The connection between the formalized hypotheses and the Hamiltonian,
the contact and index arguments, the analytic and dynamical input to
Section~\ref{sec:collision}, and the floating-point enclosure implementations
remain outside the Lean formalization.

\section{AI use declaration}\label{sec:ai}
The authors developed the geometric strategy for this paper through
their previous work \cite{LS,Hill,Small}. This includes the use of
symplectic changes of regularizing coordinates to obtain strict
convexity, and the use of transverse rotation when strict convexity is
not available in the chosen coordinates. The authors supplied this
strategy, the earlier coordinate constructions, and the numerical and
dynamical observations described in Section~\ref{sec:history} to AI tools.
One of the symplectic coordinate changes used for small mass ratios was
suggested by AI tools.

The central role of AI tools was to help develop and implement the
computer-assisted proof of strict convexity and to quantify the argument
that combines convexity with transverse rotation of the linearized flow.
They contributed to the explicit estimates, the exact-arithmetic and
interval verification programs, and the checks of these programs.
This work includes the strict-convexity
certificates in Sections~\ref{sec:low}, \ref{sec:elliptic} and
\ref{sec:polynomial}, and the additional coordinate calculations in
Section~\ref{sec:additional}. AI tools also helped develop the
transverse-rotation comparison in Section~\ref{sec:criterion} and its
uniform verification near the heavier primary for small mass ratios in
Section~\ref{sec:rotation}. These estimates turn the earlier rotation
mechanism into the lower bound $\CZ\ge3$ required for dynamical convexity.

AI tools also assisted with the collision-exclusion argument in
Section~\ref{sec:collision}, which uses the Legendrian collision circles,
analytic invariant manifolds and compact portions of the stable and
unstable manifolds. They were also used for symbolic calculations,
the supplementary Lean checks, the exposition and the bibliographic review.
The analytic reductions are given in the paper, and the computational
claims are supported by the accompanying source code, arithmetic rules
and verification output described in Section~\ref{sec:checks}. The Lean
files verify only the statements specified there; they do not constitute
a formalization of the entire proof. The authors take full responsibility
for the mathematical content, the verification programs and the accuracy
of the references.

\raggedbottom

\end{document}